\documentclass[11pt]{article}
\usepackage[T1]{fontenc}
\usepackage{lmodern}
\usepackage[tbtags]{amsmath}
\usepackage{amssymb,amsthm,mathtools}
\usepackage[a4paper,margin=22mm]{geometry}
\usepackage{microtype}
\usepackage{tikz}
\usetikzlibrary{decorations.pathreplacing}
\usepackage{enumitem}
\usepackage{booktabs}
\usepackage[unicode,colorlinks=true,linkcolor=blue,citecolor=blue,urlcolor=blue]{hyperref}

\newcommand{\COMMENT}[1]{}
\renewcommand{\COMMENT}{\footnote} 

\newtheorem{lemma}{Lemma}[section]
\newtheorem{theorem}[lemma]{Theorem}
\newtheorem{claim}[lemma]{Claim}
\newtheorem{corollary}[lemma]{Corollary}

\theoremstyle{definition}
\newtheorem{definition}[lemma]{Definition}

\newcommand{\parhead}[1]{\medskip\noindent\textbf{#1}\ }
\newlength{\capitemw}
\newcommand{\captionitems}[1]{\settowidth{\capitemw}{\figurename~0: (0)\ }%
\begin{tabular}[t]{@{}l@{\ }p{\dimexpr\textwidth-\capitemw-2pt\relax}@{}}#1\end{tabular}}
\allowdisplaybreaks

\title{Reading books with weights improves Ramsey upper bounds}
\author{Jaehoon Kim\thanks{Department of Mathematical Sciences, KAIST, South Korea. E-mail:
\href{mailto:jaehoon.kim@kaist.ac.kr}{\texttt{jaehoon.kim@kaist.ac.kr}}. Supported by the National Research Foundation of
Korea (NRF) grant funded by the Korea government (MSIT) No.~RS-2023-00210430.} \and Hong Liu\thanks{Academy of Mathematics and Systems Science, Chinese Academy of Sciences, Beijing, China. E-mail: \href{mailto:liuhong@amss.ac.cn}{\texttt{liuhong@amss.ac.cn}}.}
}
\date{}

\begin{document}

\maketitle

\begin{abstract}
We prove that the following bounds hold for sufficiently large $k$.
\[R(k,k)\leq3.546^k,\qquad R_3(k)\leq24.24^k,\qquad R_4(k)\leq249.23^k.\]
The proofs are computer-free and need only a calculator to check the chosen parameters.

Campos, Griffiths, Morris and Sahasrabudhe gave a computer-free proof of the bound $(4-2^{-7})^k$. We use the induction of Gupta, Ndiaye, Norin and Wei, which passes at each step from two vertex sets to smaller ones. We put probability weights on both sets and choose them to maximize a potential. Instead of shrinking the set of pages in a blue step, we keep all the pages and only change their weights. As a result, when the blue step fails, the red step keeps a larger guaranteed fraction of the potential than in the induction without weights.
\end{abstract}

\section{Introduction}

The Ramsey number $R(k,\ell)$ is the smallest $N$ such that every red--blue coloring of the edges of $K_N$ contains a red $K_k$ or a blue $K_\ell$. One of the main problems in Ramsey theory is to estimate $R(k,k)$. Erd\H{o}s and Szekeres~\cite{ErdosSzekeres} proved $R(k,k)\leq\binom{2k-2}{k-1}<4^k$, and Erd\H{o}s~\cite{Erdos47} proved $R(k,k)>2^{k/2}$ for $k\geq 3$.

For almost ninety years, the upper bound was improved only by subexponential factors. R\"odl (see~\cite{GrahamRodl}) was the first to improve the bound of Erd\H{o}s and Szekeres by a factor tending to zero, and Thomason~\cite{Thomason} used quasirandomness to improve it by a polynomial factor. Conlon~\cite{Conlon} and Sah~\cite{Sah} developed this approach and obtained the factors $\exp(-c(\log k)^2/\log\log k)$ and $\exp(-c(\log k)^2)$, respectively, relative to the Erd\H{o}s--Szekeres bound, for absolute constants $c>0$.

In a celebrated breakthrough, Campos, Griffiths, Morris and Sahasrabudhe~\cite{CGMS} reduced the upper bound to $(4-2^{-7})^k$ for all sufficiently large $k$, with base about $3.9922$. Their book algorithm builds a red book, a red clique together with a large set of vertices, the pages, joined in red to the whole clique. If the clique has $a<k$ vertices, a red $K_{k-a}$ among the pages completes a red $K_k$. Thus an off-diagonal bound on the pages yields a bound on $R(k,k)$. Gupta, Ndiaye, Norin and Wei~\cite{GNNW} replaced this algorithm by an induction on the orders of the cliques still needed and obtained $R(k,k)\leq 3.8^{k+o(k)}$. Lu and Wang~\cite{LW} refined this induction and obtained $R(k,k)\leq 3.69507^k$ for all sufficiently large $k$. The proofs of the last two bounds use computer calculations.

\begin{theorem}\label{thm:main}
For every sufficiently large integer $k$, we have $R(k,k)\leq 3.546^k$.
\end{theorem}

Campos, Griffiths, Morris and Sahasrabudhe wrote a great book. Gupta, Ndiaye, Norin and Wei read the book, understood it so well that they could put it back on the shelf, and replaced it by an elegant induction. Lu and Wang keep one vertex set fixed as a bookmark and pass repeatedly to blue neighborhoods in the other set. We take the book off the shelf again and put weights on the vertices of both sets.

With weights on both sets, a blue step can keep all the pages and still retain a constant fraction of a potential. We define the potential from the red edges between the two sets and choose the weights to maximize it. A vertex added to the red clique must be joined in red to each page we keep, while a vertex added to the blue clique imposes no condition on the pages. In a blue step, we keep all the pages and can move weight toward the pages joined in red to the new vertex. If the blue step fails even after this redistribution, the red step keeps a larger guaranteed fraction of the potential than in the induction of Lu and Wang (Section~\ref{sec:related}).

The larger guaranteed fraction already gives a better base in a single application. With the Erd\H{o}s--Szekeres bound on the pages, the weighted induction yields $R(k,k)\leq3.628^k$ (Corollary~\ref{cor:es}). With the guaranteed fraction of Lu and Wang and the same bound on the pages, one obtains a base of about $3.946$ (Section~\ref{sec:related}). Lu and Wang~\cite{LW} proved that, with their off-diagonal bound held fixed, no finite combination of their proof rules gives a base below $e^{1.305}=3.6876\ldots$, while our single application already gives $3.628$.

To prove Theorem~\ref{thm:main}, we read the books with weights twice. We first use the weighted induction to prove an off-diagonal bound on $R(i,j)$ for all $i$ and $j$, and we then apply it again on the diagonal with this bound.

While we were preparing our manuscript, Chen, Fan and Wang~\cite{CFW} independently used a potential maximized over weights on both sets, with a blue step that keeps all the pages. With a computer-assisted proof they obtained $R(k,k)\leq3.4451^k$ for all sufficiently large $k$. We compare the two approaches in Section~\ref{sec:related}.

For $r\geq 2$ and positive integers $a_1,\dots,a_r$, let $R(a_1,\dots,a_r)$ be the smallest $N$ such that every coloring of the edges of $K_N$ with $r$ colors contains a $K_{a_i}$ of color $i$ for some $i$, and write $R_r(k)=R(k,\dots,k)$. The Erd\H{o}s--Szekeres argument gives $R_r(k)\leq r^{rk}$. Balister, Bollob\'as, Campos, Griffiths, Hurley, Morris, Sahasrabudhe and Tiba~\cite{BBCGHMST} proved $R_r(k)\leq r^{rk}\exp(-2^{-160}r^{-12}k)$ for large $k$. Narang and Tang~\cite{NT}, Yang and Mao~\cite{YM} and Jo~\cite{Jo} improved the dependence of the saving on $r$. They did not specify the absolute constants in their bounds. We prove the following bounds.

\begin{theorem}\label{thm:three}
For every sufficiently large integer $k$, we have $R_3(k)\leq 24.24^k$ and $R_4(k)\leq249.23^k$.
\end{theorem}

These bases are lower than $27$ and $256$ by $2.76$ and $6.77$, respectively, whereas the explicit bound in~\cite{BBCGHMST} lowers them by less than $10^{-52}$. The proof needs only a calculator. In all our proofs, the parameters are simple fractions or short decimals, such as the pair $(2/7,3/4)$ in the proof of Theorem~\ref{thm:main}. The same proofs give slightly better bases with other choices.

Our induction extends to more colors. We use a book in only one color and add one vertex to a clique at each step. The algorithms of~\cite{BBCGHMST,NT,Jo} keep a book in every color, each with its own pages, and that of~\cite{YM} keeps books in several colors. Gupta, Ndiaye, Norin and Wei~\cite{GNNW} also used a single book color for off-diagonal multicolor Ramsey numbers. Their sharper induction uses big blue steps, which add many vertices to the blue clique at once. They could not extend these steps to several colors.

Balister, Bollob\'as, Campos, Griffiths, Hurley, Morris, Sahasrabudhe and Tiba wrote a book in every color and read all of them together. We choose only one of them, the book of the densest color, and we read it as a red-letter edition. We call its color red, all the other colors look like black ink, and we check which ink it is only when we step off the red letters.

\subsection*{Notation}
All logarithms are natural. For a positive integer $m$, we write $[m]=\{1,\dots,m\}$. For a real number $u$, we write $u_+=\max\{u,0\}$. Except where we treat several colors, a coloring is a red--blue coloring of the edges of a complete graph. For a vertex $v$, we write $N_R(v)$ and $N_B(v)$ for its red and blue neighborhoods. For disjoint non-empty sets $X$ and $Y$ of vertices, we write $d_R(X,Y)$ for the number of red edges between $X$ and $Y$ divided by $|X||Y|$. The red density of a coloring of $K_N$ with $N\geq2$ is the number of its red edges divided by $\binom N2$.

We outline the proofs in Section~\ref{sec:outline} and state the weighted induction in Section~\ref{sec:wi}. We apply it to two colors in Section~\ref{sec:two} and prove it in Section~\ref{sec:weightedproof}. Section~\ref{sec:more} extends it to more colors and proves Theorem~\ref{thm:three}. Section~\ref{sec:related} compares our induction with those of Lu and Wang and of Chen, Fan and Wang. Section~\ref{sec:concluding} describes how the weighted induction combines with the descents of Lu and Wang, reports bases obtained by hand and by computer, without proofs, and asks further questions.

\section{Proof outline}\label{sec:outline}

We use the induction of Gupta, Ndiaye, Norin and Wei with a potential maximized over weights on both vertex sets, so that a one-vertex blue step can keep all the pages of the red book. We first use the weighted induction to improve the off-diagonal bounds on the pages and then apply it with those bounds to complete a red clique on the diagonal.

\subsection{Books and the induction}\label{sec:onestep}

We keep two disjoint sets, a set $X$ from which we choose vertices and a set $Y$ of pages. The set $X$ shrinks at every step, and $Y$ can shrink only at a red step. At each step, we add a vertex to the red or to the blue clique and call it the pivot. The red pivots are joined in red to all of $X$ and $Y$, and the blue pivots are joined in blue to all of $X$ (Figure~\ref{fig:cliques-steps}(1)). We seek a red $K_k$ in $X\cup Y$ or a blue $K_t$ in $X$, where a red pivot lowers $k$ by one and a blue pivot lowers $t$ by one. A blue $K_\ell$ among the pages, where $\ell$ is the initial value of $t$, also suffices in our applications, so we may assume there is none.

If we keep at least $R(k,\ell)$ pages, they must contain the red $K_k$ we need. To see why a book helps, consider the diagonal case, in which $k=t=\ell$ at the start, and suppose that at red density $1/2$ every red pivot is joined in red to exactly half the pages. If we start with $m$ pages, then after $\ell-k$ red steps we keep $2^{-(\ell-k)}m$ pages and still need a red $K_k$. As $R(k,\ell)\leq\binom{k+\ell-2}{k-1}$, it suffices that
\[
 m\geq2^{\ell-k}\binom{k+\ell-2}{k-1}.
\]
Lowering $k$ by one multiplies the right side by $2(k-1)/(k+\ell-2)$, which is less than $1$ once $k<\ell$. So the right side is at most $\binom{2\ell-2}{\ell-1}<4^\ell$, the Erd\H{o}s--Szekeres bound for $R(\ell,\ell)$, and it is exponentially smaller when $\ell-k$ is a positive fraction of $\ell$. In the proof, the number of pages retained depends on the pivot, and the red steps must also keep enough of $X$.

For a pivot $v\in X$, let $X_R$ and $Y_R$ be its red neighborhoods in $X$ and $Y$, respectively, and let $X_B$ be its blue neighborhood in $X$. A red pivot must be joined in red to each page we keep. A blue pivot imposes no condition on the pages. The table compares the steps at this pivot (Figure~\ref{fig:cliques-steps}(2)--(3)).
\begin{center}
\begin{tabular}{@{}lll@{}}
\toprule
Step & New pair & Order\\
\midrule
Red step & $(X_R,Y_R)$ & $k\to k-1$\\
One-vertex blue step of~\cite{GNNW,LW} & $(X_B,Y_R)$ & $t\to t-1$\\
Our blue step & $(X_B,Y)$ & $t\to t-1$\\
\bottomrule
\end{tabular}
\end{center}
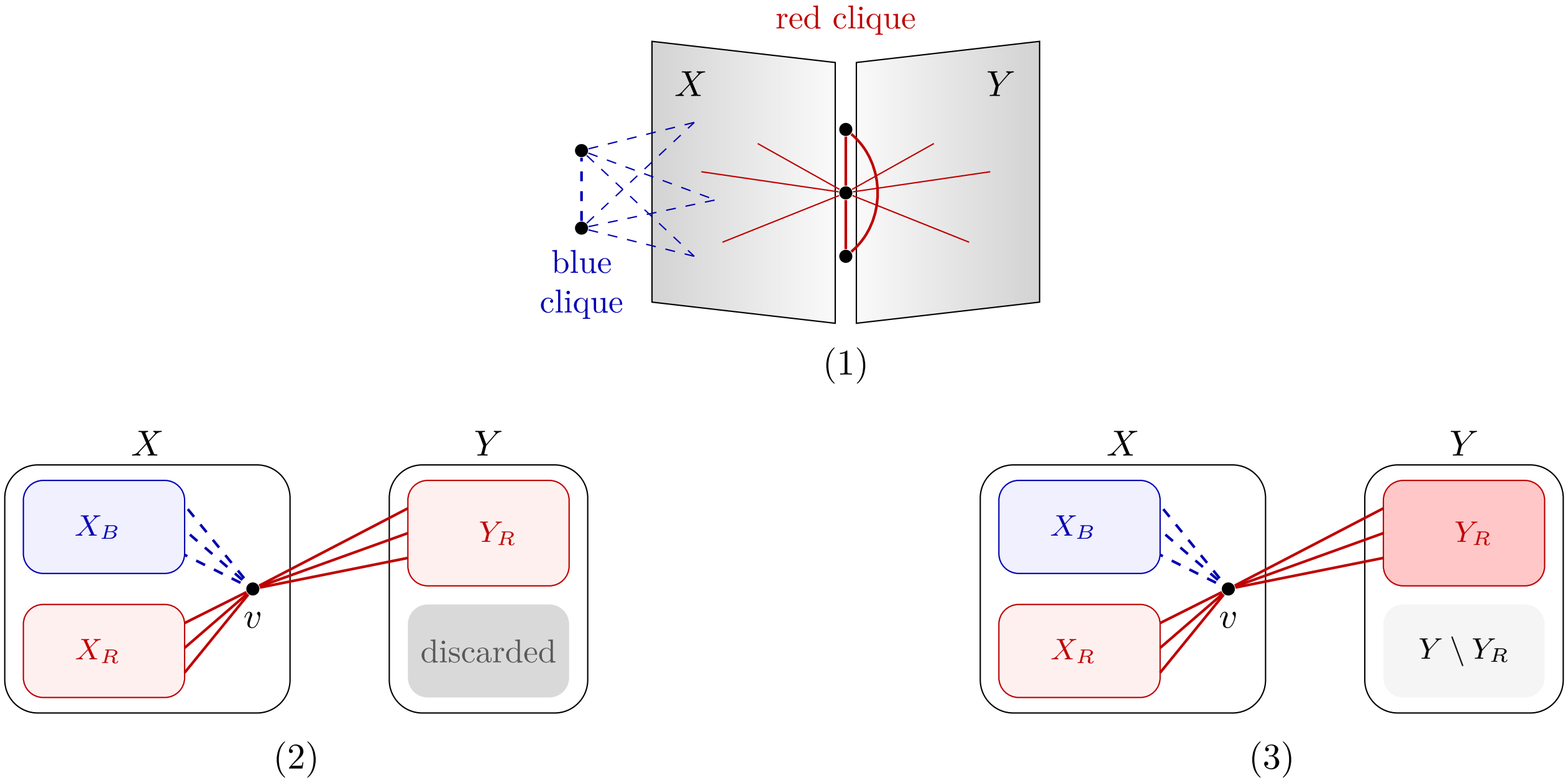
\begin{figure}[ht]
\centering
\begin{tikzpicture}[x=1cm,y=1cm,scale=0.75,
  vtx/.style={circle,fill=black,inner sep=1.4pt},
  rede/.style={red!75!black,thick},
  bluee/.style={blue!70!black,thick,dashed}]
\shade[left color=gray!35,right color=gray!4] (0,0.35) -- (2.6,0.05) -- (2.6,3.75) -- (0,4.05) -- cycle;
\draw (0,0.35) -- (2.6,0.05) -- (2.6,3.75) -- (0,4.05) -- cycle;
\shade[left color=gray!4,right color=gray!35] (2.9,0.05) -- (5.5,0.35) -- (5.5,4.05) -- (2.9,3.75) -- cycle;
\draw (2.9,0.05) -- (5.5,0.35) -- (5.5,4.05) -- (2.9,3.75) -- cycle;
\node at (0.55,3.45) {$X$};
\node at (4.95,3.45) {$Y$};
\node[vtx] (a1) at (2.75,1.0) {};
\node[vtx] (a2) at (2.75,1.9) {};
\node[vtx] (a3) at (2.75,2.8) {};
\draw[rede] (a1) -- (a2) -- (a3);
\draw[rede] (a1) to[bend right=50] (a3);
\foreach \p in {(1.0,1.2),(1.5,2.6),(0.7,2.2)} \draw[rede,thin] (a2) -- \p;
\foreach \p in {(4.5,1.2),(4.0,2.6),(4.8,2.2)} \draw[rede,thin] (a2) -- \p;
\node[red!75!black,font=\small] at (2.75,4.35) {red clique};
\node[vtx] (b1) at (-1.0,1.4) {};
\node[vtx] (b2) at (-1.0,2.5) {};
\draw[bluee] (b1) -- (b2);
\foreach \p in {(0.6,1.0),(0.9,1.8),(0.6,2.9)} {\draw[bluee,thin] (b1) -- \p; \draw[bluee,thin] (b2) -- \p;}
\node[blue!70!black,font=\small,align=center] at (-1.0,0.6) {blue\\clique};
\node at (2.75,-0.55) {(1)};
\end{tikzpicture}

\medskip
\begin{tikzpicture}[x=1cm,y=1cm,scale=0.66,
  vtx/.style={circle,fill=black,inner sep=1.4pt},
  rede/.style={red!75!black,thick},
  bluee/.style={blue!70!black,thick,dashed}]
\draw[rounded corners=10pt] (0,0) rectangle (4.6,4);
\node at (2.3,4.35) {$X$};
\draw[blue!70!black,rounded corners=6pt,fill=blue!6] (0.3,2.25) rectangle (2.9,3.75);
\node[blue!70!black,font=\footnotesize] at (1.5,3) {$X_B$};
\draw[red!75!black,rounded corners=6pt,fill=red!6] (0.3,0.25) rectangle (2.9,1.75);
\node[red!75!black,font=\footnotesize] at (1.5,1) {$X_R$};
\node[vtx,label={[label distance=1pt]below:$v$}] (i) at (4,2) {};
\foreach \y in {2.55,2.95,3.35} \draw[bluee,shorten <=2pt] (i) -- (2.9,\y);
\foreach \y in {0.65,1.05,1.45} \draw[rede] (i) -- (2.9,\y);
\draw[rounded corners=10pt] (6.2,0) rectangle (9.4,4);
\node at (7.8,4.35) {$Y$};
\fill[gray!30,rounded corners=6pt] (6.5,0.25) rectangle (9.1,1.75);
\node[gray!70!black,font=\small] at (7.8,1) {discarded};
\draw[red!75!black,rounded corners=6pt,fill=red!6] (6.5,2.05) rectangle (9.1,3.75);
\node[red!75!black,font=\footnotesize] at (7.95,2.9) {$Y_R$};
\foreach \y in {2.5,2.9,3.3} \draw[rede] (i) -- (6.5,\y);
\node at (4.7,-0.75) {(2)};
\end{tikzpicture}\hfill
\begin{tikzpicture}[x=1cm,y=1cm,scale=0.66,
  vtx/.style={circle,fill=black,inner sep=1.4pt},
  rede/.style={red!75!black,thick},
  bluee/.style={blue!70!black,thick,dashed}]
\draw[rounded corners=10pt] (0,0) rectangle (4.6,4);
\node at (2.3,4.35) {$X$};
\draw[blue!70!black,rounded corners=6pt,fill=blue!6] (0.3,2.25) rectangle (2.9,3.75);
\node[blue!70!black,font=\footnotesize] at (1.5,3) {$X_B$};
\draw[red!75!black,rounded corners=6pt,fill=red!6] (0.3,0.25) rectangle (2.9,1.75);
\node[red!75!black,font=\footnotesize] at (1.5,1) {$X_R$};
\node[vtx,label={[label distance=1pt]below:$v$}] (i) at (4,2) {};
\foreach \y in {2.55,2.95,3.35} \draw[bluee,shorten <=2pt] (i) -- (2.9,\y);
\foreach \y in {0.65,1.05,1.45} \draw[rede] (i) -- (2.9,\y);
\draw[rounded corners=10pt] (6.2,0) rectangle (9.4,4);
\node at (7.8,4.35) {$Y$};
\fill[gray!8,rounded corners=6pt] (6.5,0.25) rectangle (9.1,1.75);
\node[font=\footnotesize] at (7.8,1) {$Y\setminus Y_R$};
\draw[red!75!black,rounded corners=6pt,fill=red!22] (6.5,2.05) rectangle (9.1,3.75);
\node[red!75!black,font=\footnotesize] at (7.95,2.9) {$Y_R$};
\foreach \y in {2.5,2.9,3.3} \draw[rede] (i) -- (6.5,\y);
\node at (4.7,-0.75) {(3)};
\end{tikzpicture}
\caption[The cliques of the pivots and the steps at a pivot]{\captionitems{%
(1)&The red pivots are joined in red to $X$ and $Y$, and the blue pivots in blue to $X$.\\
(2)&The red step and the one-vertex blue step of~\cite{GNNW,LW} keep only $Y_R$ among the pages.\\
(3)&Our blue step keeps all the pages and may give more weight to $Y_R$ (darker).}}
\label{fig:cliques-steps}
\end{figure}

The difficulty is to keep all of $Y$ in a one-vertex blue step. The red density from $X_B$ to $Y$ can be much lower than that from $X_B$ to $Y_R$, which is costly for the potentials below. The earlier inductions keep all the pages in a big blue step, when they add a blue clique of many vertices and pass to its common blue neighborhood in $X$.

\parhead{The weighted potential.} Gupta, Ndiaye, Norin and Wei turned the choice of pivots one at a time into an induction. They measure the current pair by a single number called the potential. At each step they take a red or a blue step that keeps a fixed fraction of the potential. The induction hypothesis is a lower bound on the potential in terms of $k$ and $t$. Let $p\in(0,1)$ be a lower bound on the initial red density between the sets. Their potential is $(d_R(X,Y)-p_*)_+^M|X||Y|$, where $d_R(X,Y)$ is the red density, $M$ is a large exponent and the subtracted density $p_*$ lies slightly below $p$ and depends on $k$ and $t$. The power $M$ makes a decrease in the red density costly. Lu and Wang use $|X|^w|Y|$ in place of $|X||Y|$, with an exponent $w>0$, since only the number of pages matters at the end. To keep all the pages in a blue step, we replace the sizes by probability weights $P$ on $X$ and $Q$ on $Y$, and we keep $M$ and $p_*$ fixed. With $\chi(xy)$ equal to one for red and zero for blue, we define
\[
 \Delta(P,Q)=\sum_{x\in X,\,y\in Y}P(x)^{1-w/M}Q(y)^{1-1/M}\big(\chi(xy)-p_*\big),
 \qquad \Phi(P,Q)=\Delta(P,Q)_+^M,
\]
and let $\Phi(X,Y)$ be the maximum of $\Phi(P,Q)$ over both distributions. The exponents $1-w/M$ and $1-1/M$ are chosen so that uniform weights give exactly $(d_R(X,Y)-p_*)_+^M|X|^w|Y|$, the potential of Lu and Wang except that their $p_*$ depends on $k$ and $t$. Thus $\Phi(X,Y)$ is at least this expression, and the initial potential is at least $(p-p_*)^M|X|^w|Y|$.

\parhead{The step we repeat.} Fix $0<\mu<1$. The blue step fails if it keeps less than the fraction $\mu^w$ of the potential. When it fails at a suitable pivot, the guaranteed fraction for the red step is $\kappa(p,\mu,w)$ in the limit of large $M$ (Definition~\ref{def:kappa}). We may use any red fraction $\lambda$ strictly between zero and this guarantee. By Claim~\ref{cl:dich}, we can choose $M$ and $p_*$ so that whenever the non-empty sets satisfy $\Phi(X,Y)\geq|Y|$, some pivot satisfies
\[
 \Phi(X_B,Y)\geq\mu^w\Phi(X,Y)\qquad\text{or}\qquad\Phi(X_R,Y_R)\geq\lambda\Phi(X,Y).
\]
We take a step that keeps its fraction and choose the weights again on the new sets. Both steps add a single pivot, so we do not need big blue steps.

\parhead{The end of the induction.} Suppose we have a constant $C>0$ such that $R(i,\ell)\leq C\lambda^{-i}$ for every $1\leq i\leq k$. We start with $\Phi(X,Y)\geq C\lambda^{-k}\mu^{-wt}$. Lowering $k$ by one multiplies the right side by $\lambda$, and lowering $t$ by one multiplies it by $\mu^w$. Thus each step preserves the bound for the new values of $k$ and $t$. We continue until $k$ or $t$ reaches zero or the potential falls below $|Y|$. In the first case, the pivots of that color form the clique we seek. In the second, if $k,t\geq1$, we have
\[
 |Y|>\Phi(X,Y)\geq C\lambda^{-k}\mu^{-wt}\geq R(k,\ell).
\]
Since the pages contain no blue $K_\ell$, we find a red $K_k$ there to add to the red pivots.

\subsection{Why the weights help}\label{sec:whyweights}

Suppose that $\Phi(X,Y)>0$ and take weights $P,Q$ with $\Phi(P,Q)=\Phi(X,Y)$. As the potential of a pair is a maximum over all probability distributions on its sets, we obtain a lower bound on it by presenting a choice of distributions. To show that one of the two steps keeps its fraction, we present one choice for the blue step and another for the red step, both built from $P$ and $Q$.

We arrange the terms of $\Delta(P,Q)$ in a matrix with a row for each vertex of $X$ and a column for each vertex of $Y$. For $S\subseteq X$ and $T\subseteq Y$, the \emph{contribution} of the block $S\times T$ is
\[
 \frac{1}{\Delta(P,Q)}\sum_{x\in S,\,y\in T}P(x)^{1-w/M}Q(y)^{1-1/M}\big(\chi(xy)-p_*\big),
\]
the sum of its entries divided by $\Delta(P,Q)$. The contribution of a vertex is that of its row or column.

For the analysis, we first observe that the contribution of each vertex equals its weight, by the maximality of $P$ and $Q$. Indeed, consider a vertex $x$ of $X$ with $P(x)>0$. Its row sum $r_x$ is $P(x)^{1-w/M}$ times a number that does not depend on $P$, so
\[
 \frac{\partial r_x}{\partial P(x)}=\Big(1-\frac wM\Big)\frac{r_x}{P(x)}.
\]
Only the row of $x$ depends on $P(x)$, so this is also the derivative of $\Delta(P,Q)$ with respect to $P(x)$. If two vertices of $X$ with positive weight had different values of $r_x/P(x)$, moving a little weight from the vertex with the smaller value to the other would raise $\Delta(P,Q)$ and hence the potential. So all vertices of $X$ with positive weight have the same $r_x/P(x)$. As the row sums add up to $\Delta(P,Q)$, the weights add up to one and a vertex of weight zero has row sum zero, this common value is $\Delta(P,Q)$. Thus the contribution $r_x/\Delta(P,Q)$ of each vertex $x$ equals $P(x)$. The same argument applies to $Y$. The proof of Claim~\ref{cl:max}\ref{it:M1} obtains this equality from H\"older's inequality.

Now we can estimate how the potential changes in a blue step. Let $v$ be a pivot whose red neighbors among the pages have weight $q=Q(Y_R)>p_*$ (Claim~\ref{cl:max}\ref{it:M2}), and write $b=P(X_B)$. By the above equality, the rows of $X_B$ have total sum $b\Delta(P,Q)$. If $b>0$, we condition $P$ on $X_B$ by giving each $x\in X_B$ weight $P(x)/b$ and keep the page weights unchanged. This multiplies every entry in these rows by $b^{-(1-w/M)}$, so their sum becomes $b^{w/M}\Delta(P,Q)$ and the potential becomes at least $b^w\Phi(X,Y)$. Thus $b\geq\mu$ suffices for the blue step to succeed. If the weights were fixed to be uniform, this calculation could fail. The rows of $X_B$ could then have total sum less than $b\Delta(P,Q)$, for example when the red density from $X_B$ to $Y$ is lower than that from $X$ to $Y$.

\begin{figure}[ht]
\centering
\begin{tikzpicture}[x=1cm,y=1cm,scale=0.8]
\fill[red!22] (0,1.6) rectangle (2.6,2.6);
\fill[gray!22] (0,0) rectangle (2.6,1.6);
\draw (0,0) rectangle (4.2,2.6);
\draw (2.6,0) -- (2.6,2.6);
\draw (0,1.6) -- (4.2,1.6);
\node[font=\footnotesize,align=center] at (1.3,2.1) {positive\\ excess};
\node[font=\footnotesize,align=center] at (1.3,0.8) {negative\\ excess};
\node[left,font=\footnotesize] at (0,2.1) {$X_B$};
\node[left,font=\footnotesize] at (0,0.8) {$X_R\cup\{v\}$};
\node[above,font=\footnotesize] at (1.3,2.6) {$Y_R$};
\node[above,font=\footnotesize] at (3.4,2.6) {$Y\setminus Y_R$};
\draw[decorate,decoration={brace,amplitude=4pt,mirror}] (0.05,-0.1) -- (2.55,-0.1)
 node[midway,below=4pt,font=\footnotesize] {contribution $Q(Y_R)$};
\draw[decorate,decoration={brace,amplitude=4pt}] (4.3,2.55) -- (4.3,1.65)
 node[midway,right=4pt,font=\footnotesize] {contribution $P(X_B)$};
\end{tikzpicture}
\caption{With weights maximizing the potential, the excesses sum to zero in each row and column. The blue step can use both blocks of the $X_B$ row. The red step keeps $X_R\times Y_R$, omitting the pivot from the shaded lower block.}
\label{fig:excess}
\end{figure}
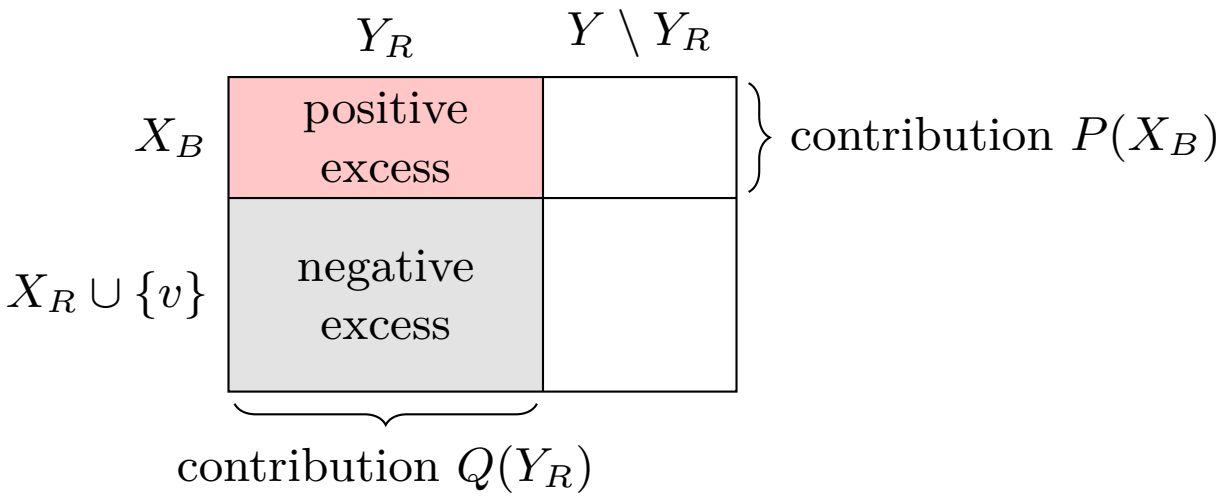

If $b<\mu$, the estimate above does not suffice, and both steps depend on how the red edges from $X_B$ are spread over the pages. We measure this by the \emph{excess} of a block $S\times T$, which is $M$ times the difference between the contribution of $S\times T$ and $P(S)Q(T)$. As $X\setminus X_B=X_R\cup\{v\}$ and the column of $Y_R$ has contribution $q$, the blocks $X_B\times Y_R$ and $(X_R\cup\{v\})\times Y_R$ have equal and opposite excesses (Figure~\ref{fig:excess}). If the excess of $(X_R\cup\{v\})\times Y_R$ is nonnegative, the red step keeps nearly the fraction $p(1-b)^w$ of the potential, which is more than $p(1-\mu)^w\geq\kappa(p,\mu,w)$, so the red step succeeds. Here, we use the hypothesis $\Phi(X,Y)\geq|Y|$ to show that deleting $v$ costs little. If the excess of $X_B\times Y_R$ is positive, we write $\eta>0$ for this excess divided by $bq$. Moving page weight toward $Y_R$ then helps the blue step, while the red step loses, and we compare the two below (Section~\ref{sec:twosteps}).

Along the curve where the guaranteed blue fraction equals $\mu^w$, raising $\eta$ from $0$ to a small $\varepsilon$ lowers $b$ only from $\mu$ to $\mu-O(\varepsilon^2)$, while the red step loses a fraction of $\Theta(\varepsilon)$. So the worst case for the red step does not occur at $\eta=0$.

To see this, consider a block $S\times T$ and let $u$ be its excess divided by $P(S)Q(T)$. Then $u=\eta$ for $X_B\times Y_R$, $u=-q\eta/(1-q)$ for $X_B\times(Y\setminus Y_R)$ and $u=-b\eta/(1-b)$ for $(X_R\cup\{v\})\times Y_R$. By the definition of the excess, with the weights conditioned on $S$ and on $T$, the potential at these weights is
\[
 P(S)^wQ(T)\Big(1+\frac uM\Big)_+^M\Phi(X,Y),
\]
and $(1+u/M)_+^M$ tends to $e^u$ as $M\to\infty$.

In the blue step, we condition $P$ on $X_B$ and keep all of $Y$, with the weights within $Y_R$ and within $Y\setminus Y_R$ unchanged. If we give $Y_R$ and $Y\setminus Y_R$ total weights proportional to the potentials just computed for the blocks $X_B\times Y_R$ and $X_B\times(Y\setminus Y_R)$, a calculation shows that the potential becomes the sum of these two potentials. The blue step therefore keeps at least roughly the fraction
\[
 b^w\Big(qe^{\eta}+(1-q)e^{-q\eta/(1-q)}\Big).
\]
The first term comes from the block $X_B\times Y_R$, which the one-vertex blue step of~\cite{GNNW,LW} keeps. The second comes from $X_B\times(Y\setminus Y_R)$ and is the gain from keeping all the pages. As this fraction is nondecreasing in $q$, $q>p_*$ and $p_*$ is close to $p$, it is nearly at least $b^w\varphi_p(\eta)$, where
\[
 \varphi_p(\eta)=pe^\eta+(1-p)e^{-p\eta/(1-p)}.
\]
For $p=1/2$, this bound is $b^w\cosh\eta=b^w(1+\eta^2/2+O(\eta^4))$, so for small $\eta$ the blue step gains only $O(\eta^2)$. The red step keeps the block $(X_R\cup\{v\})\times Y_R$ without $v$, so it keeps nearly the fraction
\[
 p(1-b)^we^{-b\eta/(1-b)},
\]
and for small $\eta$ it loses a fraction of $\Theta(\eta)$.

For large $\eta$, however, the blue step keeps at least the fraction $b^wpe^\eta$ as $M$ tends to infinity, so it fails only if $b<\mu(pe^\eta)^{-1/w}$. Then $b$ and $b\eta$ are small, so the red step keeps nearly the fraction $p$, more than $p(1-\mu)^w$. The worst case lies in between, and there the red step still keeps nearly the fraction $\kappa(p,\mu,w)$.

\subsection{Reading the books more than once}\label{sec:outlineapps}

The weighted induction needs an off-diagonal bound on the pages, and we also use it to prove such bounds. For two colors, we call a pair $(\lambda,\nu)\in(0,1)^2$ admissible if there is a constant $C$ such that $R(i,j)\leq C\lambda^{-i}\nu^{-j}$ for all $i,j\geq1$. For fixed $\ell$, this gives the bound $R(i,\ell)\leq(C\nu^{-\ell})\lambda^{-i}$ needed at the end of the induction. The Erd\H{o}s--Szekeres bound gives the admissible pairs $(\lambda,1-\lambda)$.

To bound $R(k,k)$, consider a coloring of $K_N$ and call the denser color red. By Lemma~\ref{lem:cut}, we can partition its vertices into two sets of size at least $N/3$ with red density at least $p=1/2$ between them. The initial potential is then at least a constant times $N^{1+w}$. With $t=\ell=k$, the induction needs it to be at least a constant times $(\lambda\nu\mu^w)^{-k}$. So for an admissible pair $(\lambda,\nu)$ with $\lambda<\kappa(1/2,\mu,w)$, it suffices that
\[
 N\geq C'(\lambda\nu\mu^w)^{-k/(1+w)}
\]
for a constant $C'$. The Erd\H{o}s--Szekeres pair $(1/5,4/5)$ with $\mu=19/40$ and $w=1$ already gives a base below $3.628$.

To prove Theorem~\ref{thm:main}, we read the books with weights twice. The condition $\lambda<\kappa(1/2,\mu,w)$ does not involve $\nu$, so a larger $\nu$ at the same $\lambda$, $\mu$ and $w$ gives a smaller base. First we raise the second entry of the Erd\H{o}s--Szekeres pair $(2/7,5/7)$ to $3/4$. By symmetry, it suffices to show that $(3/4,2/7)$ is admissible. If the red density is at least $3/4$ or the blue density is at least $2/7$, we pass to a large neighborhood in that color and use induction on $i+j$. For the remaining red densities between $5/7$ and $3/4$, we use the weighted induction with the Erd\H{o}s--Szekeres bound on the pages (Lemma~\ref{lem:pair}). Then the pair $(2/7,3/4)$ with $\mu=7/15$ and $w=6/11$ gives a base below $3.546$, as $2/7<\kappa(1/2,7/15,6/11)$.

Our induction extends to more colors because each step adds a single pivot. For three colors, we read the books with weights three times. To complete a red book for $R(k,k,k)$, the pages need a bound on $R(j,k,k)$ for every $j\leq k$. To prove that bound with a book in another color, we need a bound on $R(a_1,a_2,k)$ for all $a_1$ and $a_2$. Starting with the Erd\H{o}s--Szekeres bound on $R(a_1,a_2,a_3)$, we replace one more $a_i$ by $k$ at each level as follows.
\[
 \underbrace{R(a_1,a_2,a_3)}_{\text{level }0}\longrightarrow\underbrace{R(a_1,a_2,k)}_{\text{level }1}\longrightarrow\underbrace{R(a_1,k,k)}_{\text{level }2}\longrightarrow\underbrace{R(k,k,k)}_{\text{level }3}.
\]
Each arrow is one application of the weighted induction. At level $s$, we take $a_i=k$ for $s$ colors $i$ and call the other colors free. If a vertex has enough neighbors in a free color, we pass to its neighborhood and reduce that $a_i$ by one. Otherwise the free colors have small enough total density that we can take the densest of these $s$ colors as red. The preceding level supplies the bound on the pages. For two colors, level one gives the off-diagonal pair and level two the diagonal bound. For three and four colors, the last level gives the bases $24.24$ and $249.23$, respectively (Theorem~\ref{thm:three}).

In each application, we keep a red book and treat all other colors together as blue. As a blue step adds a single pivot, we can choose its color after the step succeeds. We choose $h_i>0$ for each nonred color $i$ with $\sum_ih_i\leq\mu$. If the blue step succeeds, we partition $X_B$ into the sets $X_i$ of neighbors of the pivot in color $i$. By the subadditivity of $\Phi(\cdot,Y)^{1/w}$ over partitions (Section~\ref{sec:maxweights}), we have
\[
 \sum_i\Phi(X_i,Y)^{1/w}\geq\Phi(X_B,Y)^{1/w}\geq\mu\,\Phi(X,Y)^{1/w}\geq\sum_ih_i\,\Phi(X,Y)^{1/w}.
\]
So for some $i$ the pair $(X_i,Y)$ keeps at least the fraction $h_i^w$ of the potential, and we add the pivot to the clique of color $i$.

\section{The weighted induction}\label{sec:wi}

\begin{definition}\label{def:kappa}
For $p\in(0,1)$ and $\eta\geq 0$, let
\[\varphi_p(\eta)=pe^\eta+(1-p)e^{-p\eta/(1-p)}.\]
For $p,\mu\in(0,1)$ and $w>0$, let
\[
 b(\eta)=\mu\varphi_p(\eta)^{-1/w}\quad\text{for }\eta\geq0
 \qquad\text{and}\qquad
 \rho(b,\eta)=p(1-b)^we^{-b\eta/(1-b)}\quad\text{for }b\in[0,1),\ \eta\geq0,
\]
and let
\[\kappa(p,\mu,w)=\inf_{\eta\geq0}\rho\big(b(\eta),\eta\big).\]
\end{definition}

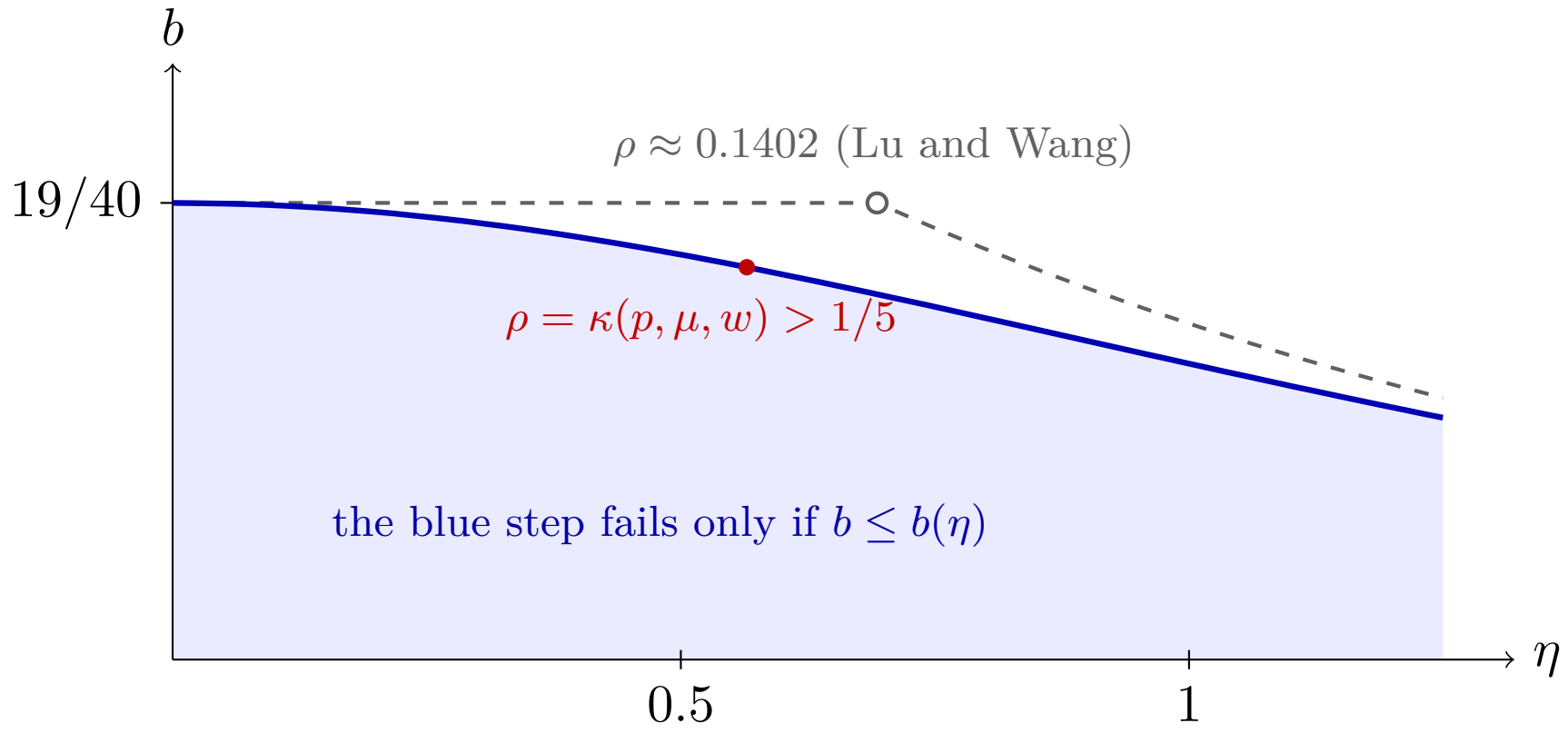
\begin{figure}[t]
\centering
\begin{tikzpicture}[x=7.4cm,y=7cm]
\fill[blue!8] (0,0) -- plot[domain=0:1.25,samples=70] (\x,{0.475/cosh(\x)}) -- (1.25,0) -- cycle;
\draw[->] (0,0) -- (1.32,0) node[right] {$\eta$};
\draw[->] (0,0) -- (0,0.62) node[above] {$b$};
\draw (.01,.475) -- (-.012,.475) node[left] {$19/40$};
\foreach \x in {0.5,1}{\draw (\x,.01) -- (\x,-.01) node[below] {$\x$};}
\draw[gray!75!black,thick,dashed] (0,.475) -- ({ln(2)},.475)
 -- plot[domain=0.69314718:1.25,samples=45] (\x,{0.95*exp(-\x)});
\draw[blue!70!black,very thick] plot[domain=0:1.25,samples=70] (\x,{0.475/cosh(\x)});
\fill[red!75!black] (0.5649489,{0.475/cosh(0.5649489)}) circle[radius=1.7pt];
\draw[gray!75!black,thick,fill=white] ({ln(2)},.475) circle[radius=2pt];
\node[gray!75!black,anchor=south,font=\footnotesize] at (.69,.492) {$\rho\approx0.1402$ (Lu and Wang)};
\node[red!75!black,anchor=north,font=\footnotesize] at (.52,.395) {$\rho=\kappa(p,\mu,w)>1/5$};
\node[blue!65!black,font=\footnotesize] at (.48,.14) {the blue step fails only if $b\leq b(\eta)$};
\end{tikzpicture}
\caption{The curve $b=b(\eta)=\mu/\cosh\eta$ (solid) and the curve $b=\min\{\mu,2\mu e^{-\eta}\}$ for the induction of Lu and Wang (dashed; Section~\ref{sec:related}), for $p=1/2$, $\mu=19/40$ and $w=1$. On each curve $\rho$ is smallest at the marked point.}
\label{fig:curves}
\end{figure}

\parhead{The origin of the formula.} In Section~\ref{sec:twosteps}, we bound the fractions of the potential kept by the blue step and by the red step at a pivot $v$ in terms of two numbers $b$ and $\eta$. In the limit, $\kappa(p,\mu,w)$ is the infimum of the red bound $\rho(b,\eta)$ subject to the blue bound $b^w\varphi_p(\eta)\leq\mu^w$. Here $b=P(X_B)$ is the weight of the blue neighborhood $X_B$ of $v$ in $X$. If $\Phi(X,Y)\geq|Y|$ and both steps fail, then $P(X_B)Q(Y_R)>0$ for large $M$, and $\eta$ is the excess of $X_B\times Y_R$ (Section~\ref{sec:whyweights}) divided by $P(X_B)Q(Y_R)$. Both bounds are nondecreasing in $q=Q(Y_R)$ for fixed $b$ and $\eta$, so we use $q>p-1/M$ in both. As $M$ tends to infinity, the blue step then keeps at least the fraction $b^w\varphi_p(\eta)$ of the potential and the red step at least the fraction $\rho(b,\eta)$, for the reasons explained in Section~\ref{sec:whyweights}.
In the limit, failure of the blue step requires $b^w\varphi_p(\eta)\leq\mu^w$, that is, $b\leq b(\eta)$. By convexity of the exponential, $\varphi_p(\eta)\geq1$, and so $b(\eta)\leq\mu<1$. For fixed $\eta\geq0$, $\rho(b,\eta)$ decreases in $b\in[0,1)$. Thus $\kappa(p,\mu,w)$ is also the infimum of $\rho(b,\eta)$ over all $b\in[0,1)$ and $\eta\geq0$ with $b^w\varphi_p(\eta)\leq\mu^w$. Figure~\ref{fig:curves} shows this region.

\begin{theorem}[The weighted induction]\label{thm:weighted}
Let $p,\mu\in(0,1)$, $w>0$ and $0<\lambda<\kappa(p,\mu,w)$. There are $0<p'<p$ and $D\geq1$ such that the following holds. Let $X,Y$ be disjoint non-empty sets of vertices in a coloring, let $k,t\geq1$ be integers and let $C>0$. Suppose that
\begin{enumerate}[label=\upshape(W\arabic*)]
\item\label{it:W1} for $1\leq i\leq k$, every subset of $Y$ of size at least $C\lambda^{-i}$ contains a red $K_i$, and
\item\label{it:W2} $d_R(X,Y)\geq p'$ and $|X|^w|Y|\geq DC\lambda^{-k}\mu^{-wt}$.
\end{enumerate}
Then $X\cup Y$ contains a red $K_k$ or $X$ contains a blue $K_t$.
\end{theorem}

We prove Theorem~\ref{thm:weighted} in Section~\ref{sec:weightedproof}. By~\ref{it:W2}, the initial potential is at least $C\lambda^{-k}\mu^{-wt}$. We use~\ref{it:W1} at the end to complete the red clique in $Y$. Note that~\ref{it:W1} holds if $Y$ contains no blue $K_\ell$ for an integer $\ell\geq1$ and $R(i,\ell)\leq C\lambda^{-i}$ for $1\leq i\leq k$.

\section{Two colors}\label{sec:two}

We now apply the weighted induction to two colors. In Section~\ref{sec:admissible}, we deduce from it a bound for a coloring of $K_N$. With the Erd\H{o}s--Szekeres bound, this already gives the base $3.628$. In Section~\ref{sec:pairs}, we prove a new off-diagonal bound with the weighted induction and use it to prove Theorem~\ref{thm:main}.

\subsection{Admissible pairs}\label{sec:admissible}

\begin{definition}\label{def:admissible}
Following Lu and Wang~\cite{LW}, we call a pair $(\lambda,\nu)\in(0,1)^2$ \emph{admissible} if there is a constant $C$ such that $R(i,j)\leq C\lambda^{-i}\nu^{-j}$ for all positive integers $i,j$.
\end{definition}
By symmetry, $(\nu,\lambda)$ is admissible whenever $(\lambda,\nu)$ is. For $0<\lambda<1$, the Erd\H{o}s--Szekeres bound and the binomial theorem give
\[
 R(i,j)\leq\binom{i+j-2}{i-1}\leq\binom{i+j}{i}
 \qquad\text{and}\qquad
 \binom{i+j}{i}\lambda^i(1-\lambda)^j\leq1.
\]
Thus $(\lambda,1-\lambda)$ is admissible.

As in~\cite{GNNW,LW}, we obtain the two sets of the weighted induction from a partition of the vertices of the coloring.

\begin{lemma}\label{lem:cut}
Let $N\geq2$, and consider a coloring of $K_N$ of red density at least $p$. There is a partition $(X,Y)$ of its vertices with $|X|,|Y|\geq N/3$ and $d_R(X,Y)\geq p$.
\end{lemma}

\begin{proof}
We choose a partition $(X,Y)$ with $|X|=\lfloor N/2\rfloor$ uniformly at random. Every edge crosses it with the same probability, and $|X||Y|$ is fixed. So the expected value of $d_R(X,Y)$ is the red density, and some such partition has $d_R(X,Y)\geq p$. As $N\geq2$, we have $|Y|\geq|X|=\lfloor N/2\rfloor\geq N/3$.
\end{proof}

Applying the weighted induction to these two sets, with an admissible pair for the pages, we obtain the following corollary.

\begin{corollary}\label{cor:pair-bound}
Let $(\lambda,\nu)$ be an admissible pair, and let $p,\mu\in(0,1)$ and $w>0$ satisfy $\lambda<\kappa(p,\mu,w)$. There are $p'<p$ and $C_1\geq1$ such that for all positive integers $i$ and $j$, every coloring of $K_N$ with red density at least $p'$ and
\begin{equation}\label{eq:pair-use}
 N\geq C_1\big(\lambda^{-i}(\nu\mu^w)^{-j}\big)^{1/(1+w)}
\end{equation}
contains a red $K_i$ or a blue $K_j$.
\end{corollary}

\begin{proof}
Let $C\geq1$ be a constant for the admissible pair $(\lambda,\nu)$. Let $p'<p$ and $D$ be given by Theorem~\ref{thm:weighted}, and set $C_1=3(DC)^{1/(1+w)}$. Let $i$ and $j$ be positive integers, and consider a coloring of $K_N$ with red density at least $p'$ that satisfies~\eqref{eq:pair-use}. As $\lambda,\nu\mu^w<1$, we have $N\geq C_1\geq 3$. By Lemma~\ref{lem:cut} with $p'$ in place of $p$, there is a partition $(X,Y)$ of $V(K_N)$ with $d_R(X,Y)\geq p'$ and $|X|,|Y|\geq N/3$. If $Y$ contains a blue $K_j$, we are done. Otherwise we check the hypotheses of Theorem~\ref{thm:weighted} with $k=i$, $t=j$ and $C\nu^{-j}$ in place of $C$. As $(\lambda,\nu)$ is admissible, we have $R(m,j)\leq(C\nu^{-j})\lambda^{-m}$ for $1\leq m\leq i$. Since $Y$ contains no blue $K_j$, this implies~\ref{it:W1}. The density condition of~\ref{it:W2} holds by the choice of $(X,Y)$, and~\eqref{eq:pair-use} implies the size condition
\[
 |X|^w|Y|\geq(N/3)^{1+w}\geq D(C\nu^{-j})\lambda^{-i}\mu^{-wj}.
\]
By Theorem~\ref{thm:weighted}, we obtain a red $K_i$ in $X\cup Y$ or a blue $K_j$ in $X$.
\end{proof}

On the diagonal, we call the denser color red and take $p=1/2$ and $i=j=k$. For an admissible pair $(\lambda,\nu)$ with $\lambda<\kappa(1/2,\mu,w)$, Corollary~\ref{cor:pair-bound} then gives
\begin{equation}\label{eq:diag}
 R(k,k)\leq C_1(\lambda\nu\mu^w)^{-k/(1+w)}+1.
\end{equation}

\subsection{One application with the Erd\H{o}s--Szekeres bound}\label{sec:known}

We first apply~\eqref{eq:diag} with a pair $(\lambda,1-\lambda)$ from the Erd\H{o}s--Szekeres bound.
To check that $\lambda<\kappa(p,\mu,w)$, we use the following lower bound on $\kappa(p,\mu,w)$, which depends on a number $z>1$.

\begin{lemma}\label{lem:witness}
Let $p,\mu\in(0,1)$, $w>0$ and $z>1$, and set
\[
 \xi=1+p(z-1),\qquad b_z=\mu\big(z^p/\xi\big)^{1/w}.
\]
If $(\xi-1)(1-p)\log z\leq w(1-b_z)$, then
\[
 \kappa(p,\mu,w)\geq p(1-b_z)^w\exp\!\Big(-\frac{wb_z}{\xi-1}\Big).
\]
\end{lemma}

\begin{proof}
Let $g(\eta)=\log\rho\big(b(\eta),\eta\big)$. We write $b=b(\eta)$, and primes denote derivatives with respect to $\eta$. We show that $g$ decreases and then increases, express its minimum through the point where it is attained, and use $z$ to find a point to the left of that point.

We substitute $x=e^{\eta/(1-p)}$ and let $\zeta=1+p(x-1)$. Then $\varphi_p$ becomes a product, and
\[
 \varphi_p(\eta)=px^{1-p}+(1-p)x^{-p}=\zeta x^{-p},\qquad b=\mu\Big(\frac{x^p}{\zeta}\Big)^{1/w}.
\]
Using $\log\varphi_p=\log\zeta-p\eta/(1-p)$, $\zeta'=px/(1-p)$ and $b=\mu\varphi_p^{-1/w}$, we obtain
\[
 (\log\varphi_p)'=\frac{\zeta-1}{\zeta}\qquad\text{and}\qquad wb'=-\frac{b(\zeta-1)}{\zeta}.
\]
Differentiating $g=\log p+w\log(1-b)-b\eta/(1-b)$ then gives
\[
 g'(\eta)=\frac{b}{w\zeta(1-b)^2}H(\eta),\qquad\text{where }H(\eta)=(\zeta-1)\eta-w(1-b).
\]
Thus $g'$ has the sign of $H$.

The function $H$ increases from $H(0)=-w(1-\mu)<0$ to infinity. Indeed, for $\eta>0$ we have
\[
 H'(\eta)=\zeta'\eta+(\zeta-1)\Big(1-\frac{b}{\zeta}\Big)>0,
\]
since $\zeta'>0$, $\zeta>1$ and $b\leq\mu<1$, and $H(\eta)\geq(\zeta-1)\eta-w\to\infty$ as $\eta\to\infty$. So $H$ has a unique zero $\eta_*$, and $g$ decreases up to $\eta_*$ and increases afterwards. In particular, the infimum defining $\kappa(p,\mu,w)$ is attained at $\eta_*$. Let $b_*$ and $\zeta_*$ be the values of $b$ and $\zeta$ at $\eta_*$. As $H(\eta_*)=0$, we have $\eta_*/(1-b_*)=w/(\zeta_*-1)$, and so
\[
 \kappa(p,\mu,w)=F(b_*,\zeta_*),\qquad\text{where }F(b,\zeta)=p(1-b)^w\exp\!\Big(-\frac{wb}{\zeta-1}\Big).
\]
The function $F$ decreases in $b$ and increases in $\zeta$.

We do not know $\eta_*$, but the hypothesis places a known point on its left. Let $\eta_z=(1-p)\log z$. At $\eta_z$ we have $x=z$, so $\zeta=\xi$ and $b=b_z$, and the hypothesis of the lemma reads
\[
 H(\eta_z)=(\xi-1)(1-p)\log z-w(1-b_z)\leq0.
\]
Hence $\eta_z\leq\eta_*$. As $b$ decreases and $\zeta$ increases in $\eta$, we have $b_z\geq b_*$ and $\xi\leq\zeta_*$. Therefore
\[
 \kappa(p,\mu,w)=F(b_*,\zeta_*)\geq F(b_z,\xi),
\]
which is the claimed bound.
\end{proof}

All decimal values below are rounded so that each stated inequality remains true.

\begin{corollary}\label{cor:es}
For every sufficiently large integer $k$, we have $R(k,k)\leq 3.628^k$.
\end{corollary}
\begin{proof}
We take the admissible pair $(1/5,4/5)$ from the Erd\H{o}s--Szekeres bound, together with $p=1/2$, $\mu=19/40$ and $w=1$. We first check that $1/5<\kappa(1/2,19/40,1)$. In Lemma~\ref{lem:witness}, we choose $z=3.09$. Then $\xi=2.045$ and $b_z=0.475\sqrt{3.09}/2.045<0.4085$. The hypothesis of the lemma holds, since
\[
 (\xi-1)(1-p)\log z<0.59<1-b_z.
\]
As the bound of the lemma decreases in $b_z$, it yields $\kappa(1/2,19/40,1)>1/5$.

We have $3.628^2\cdot\tfrac15\cdot\tfrac45\cdot\tfrac{19}{40}>1$, so $\big(\tfrac15\cdot\tfrac45\cdot\tfrac{19}{40}\big)^{-1/2}<3.628$, and~\eqref{eq:diag} gives $R(k,k)\leq3.628^k$ for all sufficiently large $k$. This completes the proof.
\end{proof}

\subsection{Proof of \texorpdfstring{Theorem~\ref{thm:main}}{Theorem 1.1}}\label{sec:pairs}

Our proof of Theorem~\ref{thm:main} uses a better off-diagonal bound, which we prove in this section. The Erd\H{o}s--Szekeres bound gives the admissible pair $(2/7,5/7)$, and we raise its second entry to $3/4$ with the weighted induction itself.

To prove that a pair $(\sigma,\tau)\in(0,1)^2$ is admissible, it suffices to consider colorings whose red density lies strictly between $1-\tau$ and $\sigma$ (Lemma~\ref{lem:degree}). If the red density of a coloring is at least $\sigma$, some vertex has a large red neighborhood, and we may pass to it and lower $i$ by one. If the blue density is at least $\tau$, that is, the red density is at most $1-\tau$, we may likewise lower $j$.

\begin{lemma}\label{lem:degree}
Let $\sigma,\tau\in(0,1)$ and $C\geq1$. Suppose that for all integers $i,j\geq2$, every coloring of $K_N$ with $N\geq C\sigma^{-i}\tau^{-j}$, red density less than $\sigma$ and blue density less than $\tau$ contains a red $K_i$ or a blue $K_j$. Then $(\sigma,\tau)$ is admissible.
\end{lemma}

\begin{proof}
We choose $A\geq\max\{\sigma/(1-\sigma),\tau/(1-\tau)\}$. We show by induction on $i+j$ that every coloring of $K_N$ with $N+A\geq(C+A)\sigma^{-i}\tau^{-j}$ contains a red $K_i$ or a blue $K_j$. This implies $R(i,j)\leq(C+A+1)\sigma^{-i}\tau^{-j}$.

If $i=1$ or $j=1$, any vertex suffices. Let $i,j\geq2$. If the red density is at least $\sigma$, averaging the red degrees gives a vertex with $n\geq \sigma(N-1)$ red neighbors. As $A(1-\sigma)\geq \sigma$, we have
\[
 n+A\geq \sigma(N+A)\geq(C+A)\sigma^{-(i-1)}\tau^{-j}.
\] By the induction hypothesis its red neighborhood contains a red $K_{i-1}$ or a blue $K_j$, and a red $K_{i-1}$ together with the vertex forms a red $K_i$. If the blue density is at least $\tau$, the same argument applies with $(i,j-1)$. Otherwise the red density is less than $\sigma$ and the blue density is less than $\tau$. As $\sigma^{-i}\tau^{-j}\geq1$, the bound on $N+A$ implies $N\geq C\sigma^{-i}\tau^{-j}$, and the hypothesis applies.
\end{proof}

\begin{lemma}\label{lem:pair}
The pair $(2/7,3/4)$ is admissible.
\end{lemma}
\begin{proof}
By symmetry, it suffices to show that $(\sigma,\tau)=(3/4,2/7)$ is admissible. By Lemma~\ref{lem:degree}, we only need to consider colorings whose red density lies strictly between $5/7$ and $3/4$, and so we apply Corollary~\ref{cor:pair-bound} with $p=1-\tau=5/7$.

We take $w=3/2$ and the admissible pair $(\lambda,1-\lambda)$ from the Erd\H{o}s--Szekeres bound. Then the bound~\eqref{eq:pair-use} reads $N\geq C_1\sigma^{-i}\tau^{-j}$ if $\lambda^{2/5}=\sigma$ and $((1-\lambda)\mu^{3/2})^{2/5}=\tau$. We choose $\lambda$ and $\mu$ in this way, that is,
\[
 \lambda=\sigma^{5/2}=0.48713\ldots\qquad\text{and}\qquad\mu=\Big(\frac{\tau^{5/2}}{1-\lambda}\Big)^{2/3}<0.19345.
\]
In Lemma~\ref{lem:witness}, we take $z=4.85$, with the upper bound $0.19345$ in place of $\mu$. The hypothesis holds, since
\[
 (\xi-1)(1-p)\log z<1.243<\tfrac32(1-b_z).
\]
The lemma gives $\kappa(p,0.19345,3/2)>\lambda$. As $b(\eta)$ increases in $\mu$ and $\rho(b,\eta)$ decreases in $b$, $\kappa(p,\mu,3/2)$ decreases in $\mu$, and so $\kappa(p,\mu,3/2)>\lambda$. Let $p'<p$ and $C_1$ be given by Corollary~\ref{cor:pair-bound} for the pair $(\lambda,1-\lambda)$.

Let $i,j\geq2$, and consider a coloring of $K_N$ with $N\geq C_1\sigma^{-i}\tau^{-j}$ whose red density lies strictly between $1-\tau$ and $\sigma$. Its red density is greater than $1-\tau=p>p'$, so by the choice of $\lambda$ and $\mu$, Corollary~\ref{cor:pair-bound} yields a red $K_i$ or a blue $K_j$. Hence Lemma~\ref{lem:degree} with $C_1$ in place of $C$ implies that $(\sigma,\tau)$ is admissible. This proves the lemma.
\end{proof}

\begin{proof}[Proof of Theorem~\ref{thm:main}]
We use the pair $(2/7,3/4)$ of Lemma~\ref{lem:pair}, together with $p=1/2$, $w=6/11$ and $\mu=7/15$. In Lemma~\ref{lem:witness}, we take $z=2.47$. Its hypothesis holds, since
\[
 (\xi-1)(1-p)\log z<0.333<w(1-b_z).
\]
The lemma gives $\kappa(1/2,7/15,6/11)>2/7$.

The base is
\[
  \big(\tfrac27\cdot\tfrac34\cdot(7/15)^{6/11}\big)^{-11/17}
  =3.5457\ldots <3.546 .
\]
For a check by hand, this inequality is equivalent to $(3.546\cdot\tfrac27\cdot\tfrac34)^{11}(3.546\cdot\tfrac{7}{15})^6>1$. Hence~\eqref{eq:diag} gives $R(k,k)\leq3.546^k$ for all sufficiently large $k$. This completes the proof.
\end{proof}

\section{Proof of the weighted induction}\label{sec:weightedproof}

We first deduce Theorem~\ref{thm:weighted} by repeating the step in Claim~\ref{cl:dich}. We then describe the weights maximizing the potential in Section~\ref{sec:maxweights} and use them to prove the claim in Section~\ref{sec:twosteps}.

\subsection{From one step to a red book}

Let $X$ be a finite set. For a distribution $P$ on $X$ and $S\subseteq X$, we write
$P(S)=\sum_{x\in S}P(x)$, and for $P(S)>0$, we write $P_S$ for the conditional distribution
$P_S(x)=P(x)/P(S)$ on $S$.  Fix a coloring, and let $\chi(xy)=1$ if $xy$ is red and $\chi(xy)=0$ otherwise.

Throughout this section, $p$, $\mu$, $w$ and $\lambda$ are as in Theorem~\ref{thm:weighted}, and we write $\kappa$ for $\kappa(p,\mu,w)$. For $p_*\in(0,p)$ and a real number $M>\max\{1,w\}$, let $\alpha=1-w/M$ and $\gamma=1-1/M$. For disjoint sets $X,Y$ and distributions $P$ on $X$ and $Q$ on $Y$, let
\[\Delta(P,Q)=\sum_{x\in X,\,y\in Y}P(x)^\alpha Q(y)^\gamma \big(\chi(xy)-p_*\big)\qquad\text{and}\qquad\Phi(P,Q)=\Delta(P,Q)_+^M.\]
For disjoint non-empty sets $X,Y$, let $\Phi(X,Y)$ be the maximum of $\Phi(P,Q)$ over all distributions $P$ on $X$ and $Q$ on $Y$, and let $\Phi(X,Y)=0$ if $X$ or $Y$ is empty. The maximum exists by compactness. If $P$ and $Q$ are uniform, then $\Delta(P,Q)=|X|^{w/M}|Y|^{1/M}\big(d_R(X,Y)-p_*\big)$, so
\begin{equation}\label{eq:uniform}
\Phi(X,Y)\geq(d_R(X,Y)-p_*)_+^M|X|^w|Y|.
\end{equation}

For a vertex $v\in X$, let $X_B=N_B(v)\cap X$, $X_R=N_R(v)\cap X$ and $Y_R=N_R(v)\cap Y$.

\begin{claim}\label{cl:dich}
Let $M$ be sufficiently large in terms of $p,\mu,w$ and $\lambda$, and let $p_*=p-1/M$. For the potential with these $M$ and $p_*$, if $X,Y$ are disjoint non-empty sets with $\Phi(X,Y)\geq|Y|$, then some $v\in X$ satisfies
\[
 \Phi(X_B,Y)\geq\mu^w\Phi(X,Y)\qquad\text{or}\qquad\Phi(X_R,Y_R)\geq\lambda\Phi(X,Y).
\]
\end{claim}

\begin{proof}[Proof of Theorem~\ref{thm:weighted}]
Let $M$ be as in Claim~\ref{cl:dich}, and let $p_*=p-1/M$. We choose $p'=p-1/(2M)$ and $D=(2M)^M$ in~\ref{it:W2}. Then $0<p_*<p'<p\leq1\leq D$ and $(p'-p_*)^MD=1$. By~\ref{it:W2} and~\eqref{eq:uniform}, we have
\begin{equation}\label{eq:start}
\Phi(X,Y)\geq(p'-p_*)^M|X|^w|Y|\geq(p'-p_*)^MDC\lambda^{-k}\mu^{-wt}=C\lambda^{-k}\mu^{-wt}.
\end{equation}

Let $(X',Y')$ be the current pair, at first $(X,Y)$, and let $k_0$ and $t_0$ be the numbers of red and blue pivots chosen so far. We choose the pivots one by one and keep the lower bound
\[\Phi(X',Y')\geq C\lambda^{-(k-k_0)}\mu^{-w(t-t_0)},\]
which holds at the start by~\eqref{eq:start}. We continue as long as $k_0<k$, $t_0<t$ and $\Phi(X',Y')\geq|Y'|$. At each step, we choose a vertex $v\in X'$ as in Claim~\ref{cl:dich} and use $X_B,X_R,Y_R$ for the corresponding neighborhoods in $X',Y'$. If $\Phi(X_B,Y')\geq\mu^w\Phi(X',Y')$, we choose $v$ as a blue pivot and replace $X'$ by $X_B$. Otherwise $\Phi(X_R,Y_R)\geq\lambda\Phi(X',Y')$, and we choose $v$ as a red pivot and replace $(X',Y')$ by $(X_R,Y_R)$.

A blue step increases $t_0$ by one, and a red step increases $k_0$ by one. Thus the right side of the bound is multiplied by $\mu^w$ or $\lambda$, respectively. By our choice of $v$, the potential is multiplied by at least the same factor, so we keep the bound. In particular, the potential stays positive and both sets remain non-empty. As each step removes $v$ from $X'$, we eventually stop.

Every later pivot lies in the red neighborhood of each earlier red pivot and the blue neighborhood of each earlier blue pivot. Hence the red pivots form a red $K_{k_0}$ and the blue pivots form a blue $K_{t_0}$ in $X$. Also, every red step restricts the second set to the red neighborhood of its pivot, so all edges from the red pivots to $Y'$ are red. If $k_0=k$ or $t_0=t$, we are done. Otherwise $k-k_0$ and $t-t_0$ are positive, and the process stopped with $\Phi(X',Y')<|Y'|$. As $\mu<1$, the bound we kept yields
\[|Y'|>\Phi(X',Y')\geq C\lambda^{-(k-k_0)}\mu^{-w(t-t_0)}\geq C\lambda^{-(k-k_0)}.\]
As $Y'\subseteq Y$ and $1\leq k-k_0\leq k$, we can apply~\ref{it:W1} to find a red $K_{k-k_0}$ in $Y'$. This clique and the red pivots form a red $K_k$ in $X\cup Y$.
\end{proof}

\subsection{The weights maximizing the potential}\label{sec:maxweights}

To find the pivot and to bound the potential of the two new pairs, we describe the weights maximizing the potential. Section~\ref{sec:twosteps} uses the subadditivity~\eqref{eq:partition} of $\Phi(\cdot,T)^{1/w}$ over partitions, the potential~\eqref{eq:singleton} of a single vertex and Claim~\ref{cl:max}. All three come from one identity. Let $d>1$ and let $c_1,\ldots,c_m$ be real numbers. Then
\begin{equation}\label{eq:holder}
\max\Big\{\Big(\sum_i\theta_i^{1-1/d}c_i\Big)_+^d: \theta_1,\ldots,\theta_m\geq 0,\ \sum_i\theta_i=1\Big\}=\sum_i(c_i)_+^d.
\end{equation}
If the right side is positive, the maximum is attained exactly when $\theta_i$ is proportional to $(c_i)_+^d$. Indeed, as $\sum_i\theta_i=1$, H\"older's inequality with the exponents $d/(d-1)$ and $d$ gives
\[\sum_i\theta_i^{1-1/d}c_i\leq\sum_i\theta_i^{1-1/d}(c_i)_+\leq\Big(\sum_i(c_i)_+^d\Big)^{1/d}.\]
If all $c_i\leq 0$, both sides of~\eqref{eq:holder} vanish. Otherwise equality holds only when $\theta_i$ is proportional to $(c_i)_+^d$, and these $\theta_i$ give equality in both steps, since $\theta_i=0$ whenever $c_i\leq 0$.

We apply~\eqref{eq:holder} to the weights on one side, with the weights on the other side fixed. Let $S,T$ be disjoint non-empty sets, let $P$ be a distribution on $S$ and let $Q$ be a distribution on $T$. For $x\in S$ and $y\in T$, let
\[c_x(Q)=\sum_{y\in T}Q(y)^\gamma\big(\chi(xy)-p_*\big)\qquad\text{and}\qquad c_y(P)=\sum_{x\in S}P(x)^\alpha\big(\chi(xy)-p_*\big).\]
Then
\[\Delta(P,Q)=\sum_{x\in S}P(x)^\alpha c_x(Q)=\sum_{y\in T}Q(y)^\gamma c_y(P).\]
We have $\Phi(P,Q)^{1/w}=\Delta(P,Q)_+^{M/w}$ and $\alpha=1-w/M$, so~\eqref{eq:holder} applies with $d=M/w>1$. It applies to $\Phi(P,Q)$ itself with $d=M>1$, as $\gamma=1-1/M$. Thus
\begin{equation}\label{eq:oneside}
\max_P\Phi(P,Q)^{1/w}=\sum_{x\in S}c_x(Q)_+^{M/w}\qquad\text{and}\qquad\max_Q\Phi(P,Q)=\sum_{y\in T}c_y(P)_+^{M},
\end{equation}
where the maxima are over all distributions $P$ on $S$ and $Q$ on $T$, respectively.

The first identity shows that $\Phi(\cdot,T)^{1/w}$ is subadditive over partitions. Let $S_1,\ldots,S_m$ partition $S$. For each $Q$, the sum over $x\in S$ in~\eqref{eq:oneside} splits into the sums over the $S_i$. By~\eqref{eq:oneside} for $S_i$ and $T$, the sum over $S_i$ is at most $\Phi(S_i,T)^{1/w}$, and it is $0$ if $S_i$ is empty. Maximizing over $Q$, we obtain
\begin{equation}\label{eq:partition}
\Phi(S,T)^{1/w}\leq\sum_{i=1}^m\Phi(S_i,T)^{1/w}.
\end{equation}

For $S=\{v\}$ and non-empty $T$, we have $P(v)=1$ and $c_y(P)=\chi(vy)-p_*$. By the second identity in~\eqref{eq:oneside},
\begin{equation}\label{eq:singleton}
\Phi(\{v\},T)=(1-p_*)^M|N_R(v)\cap T|.
\end{equation}
Both~\eqref{eq:partition} and~\eqref{eq:singleton} also hold when a set is empty, by the definition of $\Phi$.

Now let $X,Y$ be disjoint non-empty sets, and let $P,Q$ be distributions on $X$ and $Y$ with $\Phi(P,Q)=\Phi(X,Y)>0$. Write $\Delta=\Delta(P,Q)>0$. For $S\subseteq X$ and $T\subseteq Y$, let
\[K(S,T)=M\bigg(\frac1\Delta\sum_{x\in S,\,y\in T}P(x)^\alpha Q(y)^\gamma\big(\chi(xy)-p_*\big)-P(S)Q(T)\bigg).\]
Here $K(S,T)/M$ is the contribution of $S\times T$ minus the product $P(S)Q(T)$ of the weights, as in Section~\ref{sec:whyweights}. We call $K(S,T)$ the \emph{excess} of $S\times T$. It may be negative, and it is additive over disjoint unions in each argument.

Claim~\ref{cl:max}\ref{it:M3} below bounds $\Phi(S,T)$ from below. Restricting to $S$ multiplies the bound by $a^w$, where $a=P(S)$, and a block with positive excess gives a factor larger than $1$. Let $f_M(u)=(1+u/M)_+^M$ for real $u$. As $M\to\infty$, we have $f_M(u)\to e^u$, and this is the reason for the factor $M$ in $K$.

\begin{claim}\label{cl:max}
The distributions $P$ and $Q$ satisfy the following.
\begin{enumerate}[label=\upshape(M\arabic*)]
\item\label{it:M1} For all $S\subseteq X$ and $T\subseteq Y$, we have $K(S,Y)=K(X,T)=0$.
\item\label{it:M2} There is $v\in X$ with $P(v)>0$ and $Q(N_R(v)\cap Y)>p_*$.
\item\label{it:M3} Let $S\subseteq X$ with $a=P(S)>0$, and let $T_1,\ldots,T_m$ partition a set $T\subseteq Y$ with $q_i=Q(T_i)>0$ for all $i$. Then
\[\Phi(S,T)\geq a^w\sum_{i=1}^mq_if_M\Big(\frac{K(S,T_i)}{aq_i}\Big)\Phi(X,Y).\]
\end{enumerate}
\end{claim}

\begin{proof}
Let $c_x=c_x(Q)$ and $c_y=c_y(P)$ for $S=X$ and $T=Y$. The distribution $P$ maximizes $\Phi(P',Q)$ over all distributions $P'$ on $X$, and $Q$ maximizes $\Phi(P,Q')$ over all distributions $Q'$ on $Y$. The maxima in~\eqref{eq:oneside} are therefore $\Delta^{M/w}>0$ and $\Delta^M>0$. The equality case of~\eqref{eq:holder}, with $d=M/w$ and with $d=M$, yields
\[(c_x)_+=\Delta P(x)^{w/M}\qquad\text{and}\qquad(c_y)_+=\Delta Q(y)^{1/M}\]
for all $x\in X$ and $y\in Y$. We multiply by $P(x)^\alpha$ and $Q(y)^\gamma$, respectively. We may omit the positive parts in the products, as $c_x>0$ whenever $P(x)>0$ and $c_y>0$ whenever $Q(y)>0$. As $\alpha+w/M=1$ and $\gamma+1/M=1$, we obtain $P(x)^\alpha c_x=\Delta P(x)$ and $Q(y)^\gamma c_y=\Delta Q(y)$.

For~\ref{it:M1}, we sum $P(x)^\alpha c_x=\Delta P(x)$ over $x\in S$ and $Q(y)^\gamma c_y=\Delta Q(y)$ over $y\in T$. The contributions of $S\times Y$ and $X\times T$ are $P(S)$ and $Q(T)$, respectively. Hence $K(S,Y)=K(X,T)=0$.

For~\ref{it:M2}, note that $c_y>0$ whenever $Q(y)>0$. As $\sum_yQ(y)\chi(xy)=Q(N_R(x)\cap Y)$, we obtain
\[0<\sum_{y\in Y}Q(y)c_y=\sum_{x\in X}P(x)^\alpha\big(Q(N_R(x)\cap Y)-p_*\big),\]
so some $v\in X$ with $P(v)>0$ has $Q(N_R(v)\cap Y)>p_*$.

For~\ref{it:M3}, we keep the conditional distributions $P_S$ and $Q_{T_i}$ and choose new total weights for the parts $T_i$. Let $\theta_1,\ldots,\theta_m\geq0$ with $\sum_i\theta_i=1$, and let $Q'$ be the distribution on $T$ with $Q'(y)=\theta_iQ_{T_i}(y)$ for $y\in T_i$. Then
\[\Delta(P_S,Q')=\sum_{i=1}^m\theta_i^\gamma\Delta(P_S,Q_{T_i}),\]
where $\Delta(P_S,Q_{T_i})$ is the sum over $S\times T_i$ with the weights $P_S$ and $Q_{T_i}$. As $\gamma=1-1/M$, \eqref{eq:holder} with $d=M$ gives
\[\Phi(S,T)\geq\max_{\theta_1,\ldots,\theta_m}\Phi(P_S,Q')=\sum_{i=1}^m\Phi(P_S,Q_{T_i}).\]
For $x\in S$ and $y\in T_i$, we have
\[P_S(x)^\alpha Q_{T_i}(y)^\gamma=a^{-\alpha}q_i^{-\gamma}P(x)^\alpha Q(y)^\gamma.\] By the definition of $K$, the sum of the terms of $\Delta$ over $S\times T_i$ is $\Delta(aq_i+K(S,T_i)/M)$. As $1-\alpha=w/M$ and $1-\gamma=1/M$, we obtain
\[\Delta(P_S,Q_{T_i})=a^{w/M}q_i^{1/M}\Delta\Big(1+\frac{K(S,T_i)}{Maq_i}\Big).\]
Raising the positive part to the power $M$ gives
\[\Phi(P_S,Q_{T_i})=a^wq_if_M\Big(\frac{K(S,T_i)}{aq_i}\Big)\Phi(X,Y).\]
Summing over $i$ proves~\ref{it:M3}.
\end{proof}
\subsection{Comparing the two steps}\label{sec:twosteps}

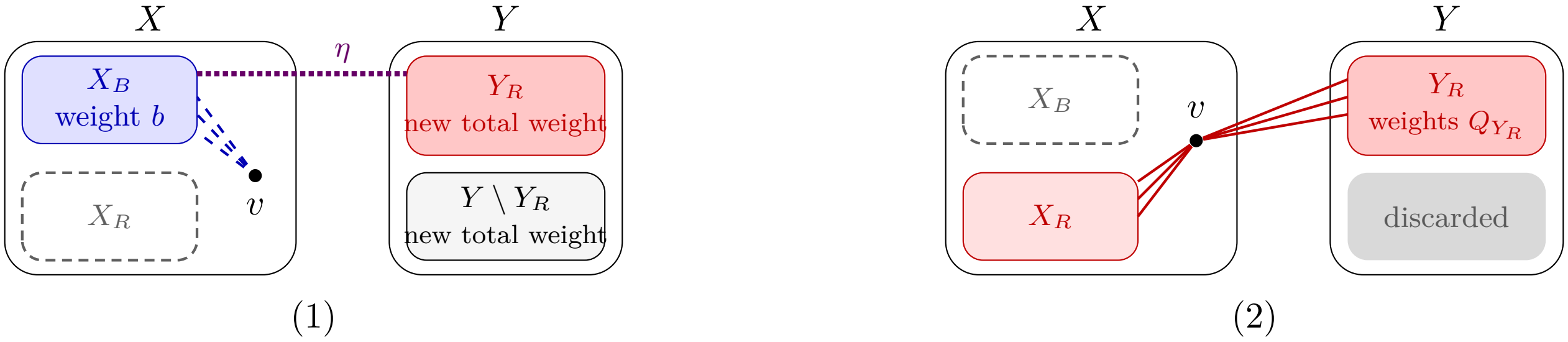
\begin{figure}[ht]
\centering
\begin{tikzpicture}[x=1cm,y=1cm,scale=0.62,
  vtx/.style={circle,fill=black,inner sep=1.4pt},
  rede/.style={red!75!black,thick},
  bluee/.style={blue!70!black,thick,dashed}]
\draw[rounded corners=10pt] (0,0) rectangle (5,4);
\node at (2.5,4.4) {$X$};
\draw[blue!70!black,rounded corners=6pt,fill=blue!12] (0.3,2.25) rectangle (3.3,3.75);
\node[blue!70!black,font=\footnotesize,align=center] at (1.8,3) {$X_B$\\ weight $b$};
\draw[gray!75!black,thick,densely dashed,rounded corners=6pt] (0.3,0.25) rectangle (3.3,1.75);
\node[gray!75!black,font=\footnotesize] at (1.8,1) {$X_R$};
\node[vtx,label={[label distance=1pt]below:$v$}] (i) at (4.3,1.7) {};
\foreach \y in {2.45,2.75,3.05} \draw[bluee,shorten <=2pt] (i) -- (3.3,\y);
\draw[rounded corners=10pt] (6.6,0) rectangle (10.6,4);
\node at (8.6,4.4) {$Y$};
\draw[red!75!black,rounded corners=6pt,fill=red!22] (6.9,2.05) rectangle (10.3,3.75);
\node[red!75!black,font=\footnotesize,align=center] at (8.6,2.9) {$Y_R$\\ {\scriptsize new total weight}};
\draw[rounded corners=6pt,fill=gray!8] (6.9,0.25) rectangle (10.3,1.75);
\node[font=\footnotesize,align=center] at (8.6,1) {$Y\setminus Y_R$\\ {\scriptsize new total weight}};
\draw[violet!80!black,densely dotted,line width=1.6pt] (3.3,3.45) -- (6.9,3.45);
\node[violet!80!black,font=\footnotesize] at (5.8,3.8) {$\eta$};
\node at (5.3,-0.75) {(1)};
\end{tikzpicture}\hfill
\begin{tikzpicture}[x=1cm,y=1cm,scale=0.62,
  vtx/.style={circle,fill=black,inner sep=1.4pt},
  rede/.style={red!75!black,thick},
  bluee/.style={blue!70!black,thick,dashed}]
\draw[rounded corners=10pt] (0,0) rectangle (5,4);
\node at (2.5,4.4) {$X$};
\draw[gray!75!black,thick,densely dashed,rounded corners=6pt] (0.3,2.25) rectangle (3.3,3.75);
\node[gray!75!black,font=\footnotesize] at (1.8,3) {$X_B$};
\draw[red!75!black,rounded corners=6pt,fill=red!12] (0.3,0.25) rectangle (3.3,1.75);
\node[red!75!black,font=\footnotesize] at (1.8,1) {$X_R$};
\node[vtx,label={[label distance=1pt]above:$v$}] (i) at (4.3,2.3) {};
\foreach \y in {1.0,1.3,1.6} \draw[rede] (i) -- (3.3,\y);
\draw[rounded corners=10pt] (6.6,0) rectangle (10.6,4);
\node at (8.6,4.4) {$Y$};
\draw[red!75!black,rounded corners=6pt,fill=red!22] (6.9,2.05) rectangle (10.3,3.75);
\node[red!75!black,font=\footnotesize,align=center] at (8.6,2.9) {$Y_R$\\ {\scriptsize weights $Q_{Y_R}$}};
\fill[gray!30,rounded corners=6pt] (6.9,0.25) rectangle (10.3,1.75);
\node[gray!70!black,font=\footnotesize] at (8.6,1) {discarded};
\foreach \y in {2.75,3.05,3.35} \draw[rede] (i) -- (6.9,\y);
\node at (5.3,-0.75) {(2)};
\end{tikzpicture}
\caption[The two steps at the pivot]{\captionitems{%
\multicolumn{2}{@{}l@{}}{The two steps at the pivot $v$.}\\
(1)&The blue step keeps all of $Y$. The dotted segment marks the block $X_B\times Y_R$.\\
(2)&The red step keeps only $Y_R$.}}
\label{fig:steps}
\end{figure}

To prove Claim~\ref{cl:dich}, we bound $\Phi(X_B,Y)$ and $\Phi(X_R,Y_R)$ using the excess of $X_B\times Y_R$. Let $P,Q$ be weights maximizing the potential and let $v$ be a pivot as in~\ref{it:M2}, with $X_B,X_R,Y_R$ as before Claim~\ref{cl:dich} (Figure~\ref{fig:steps}). Let $b=P(X_B)$ and $q=Q(Y_R)>p_*$. For now, we assume $0<b,q<1$, which we show below when both steps fail and $M$ is large. Write $K(X_B,Y_R)=bq\eta$. By~\ref{it:M1}, the excesses in each row and column sum to zero. After dividing the excess of each block by the product of its weights, we obtain
\begin{equation}\label{eq:excess-array}
\renewcommand{\arraystretch}{1.6}
\begin{array}{c|cc}
 & Y_R & Y\setminus Y_R\\ \hline
 X_B & \eta & -\dfrac{q\eta}{1-q}\\[3pt]
 X_R\cup\{v\} & -\dfrac{b\eta}{1-b} & \dfrac{bq\eta}{(1-b)(1-q)}
\end{array}
\end{equation}
For the blue step, we use the $X_B$ row in~\ref{it:M3}, keeping the conditional distributions $P_{X_B}$, $Q_{Y_R}$ and $Q_{Y\setminus Y_R}$ and choosing the total weights of the two parts of $Y$. For the red step, we apply~\ref{it:M3} to $X_R\cup\{v\}$ with the single part $Y_R$. When $\Phi(X,Y)\geq|Y|$, deleting $v$ from $X_R\cup\{v\}$ changes the potential by a negligible fraction of $\Phi(X,Y)$ for large $M$, by~\eqref{eq:partition} and~\eqref{eq:singleton}.

In both bounds, we replace $q$ by its lower bound $p_*$. The red bound uses only $q>p_*$, and the blue bound uses the following fact. Let $\psi$ be a convex function on $\mathbb{R}$ and let $\eta$ be real. Then
\begin{equation}\label{eq:chord}
 q\psi(\eta)+(1-q)\psi\Big(-\frac{q\eta}{1-q}\Big)\quad\text{is nondecreasing in }q\in[0,1).
\end{equation}
Indeed, for $0\leq q'\leq q<1$, the point $-q'\eta/(1-q')$ is the average of $\eta$ and $-q\eta/(1-q)$ with weights $(q-q')/(1-q')$ and $(1-q)/(1-q')$. We apply convexity, multiply by $1-q'$ and add $q'\psi(\eta)$.

As noted after Definition~\ref{def:kappa}, if $b,\eta\geq0$ and $b^w\varphi_p(\eta)\leq\mu^w$, then
\begin{equation}\label{eq:kappa-bound}
 \rho(b,\eta)\geq\kappa.
\end{equation}

\begin{proof}[Proof of Claim~\ref{cl:dich}]
Suppose the claim fails. Then for arbitrarily large $M$, there are a coloring and disjoint non-empty sets $X,Y$ with $\Phi(X,Y)\geq|Y|$ for the potential with this $M$ and $p_*=p-1/M$, such that no $v\in X$ satisfies either conclusion. We consider only such $M$, and for each of them we fix such a coloring and such sets. The coloring, the sets and the pivot may depend on $M$. For each large $M$, failure of the two steps at the pivot gives three inequalities on $b$ and $\eta$. We then let $M\to\infty$ and use~\eqref{eq:kappa-bound}.

In Definition~\ref{def:kappa}, we have $b(0)=\mu$, so $\rho(b(0),0)=p(1-\mu)^w$. Hence $\lambda<\kappa\leq p(1-\mu)^w$. Let
\[
 \delta=\frac12\Big(1-\frac{\lambda}{p(1-\mu)^w}\Big)>0\qquad\text{and}\qquad\lambda_M=\big(\lambda^{1/w}+(1-p_*)^{M/w}\big)^w.
\]
As $M\to\infty$, we have $p_*\to p$ and $(1-p_*)^{M/w}\to0$, so $\lambda_M\to\lambda=(1-2\delta)p(1-\mu)^w$. Thus for all large $M$,
\begin{equation}\label{eq:lambdaM}
 \lambda_M<(1-\delta)p_*(1-\mu)^w.
\end{equation}

Fix a large $M$ satisfying~\eqref{eq:lambdaM} and sets $X,Y$ as above. Write $\Phi=\Phi(X,Y)\geq|Y|>0$, let $P,Q$ be distributions with $\Phi(P,Q)=\Phi$, and choose $v$ as in~\ref{it:M2}. As above, let $b=P(X_B)$ and $q=Q(Y_R)>p_*$. The function $f_M$ is convex on $\mathbb{R}$ since $M\geq1$. Since $f_M(0)=f_M'(0)=1$, we have $f_M(u)\geq1+u$ for all real $u$.

We first show that $b<\mu$. Suppose that $b\geq\mu$. Then $b>0$, and $K(X_B,Y)=0$ by~\ref{it:M1}. By~\ref{it:M3} with $S=X_B$ and the single part $Y$, we obtain $\Phi(X_B,Y)\geq b^w\Phi\geq\mu^w\Phi$, contrary to the failure of the blue step.

Next we use failure of the red step. Let $S=X\setminus X_B=X_R\cup\{v\}$. As the red step fails, $\Phi(X_R,Y_R)<\lambda\Phi$. By~\eqref{eq:singleton} and $|Y_R|\leq|Y|\leq\Phi$, we have $\Phi(\{v\},Y_R)\leq(1-p_*)^M\Phi$, so~\eqref{eq:partition} gives
\[\Phi(S,Y_R)^{1/w}\leq\Phi(X_R,Y_R)^{1/w}+\Phi(\{v\},Y_R)^{1/w}<\lambda_M^{1/w}\Phi^{1/w}.\]
By~\ref{it:M1}, $K(S,Y_R)=-K(X_B,Y_R)$. As $P(S)=1-b>0$ and $q>p_*$, \ref{it:M3} with the single part $Y_R$ gives
\[
 \lambda_M>\frac{\Phi(S,Y_R)}{\Phi}\geq(1-b)^wqf_M\Big(-\frac{K(X_B,Y_R)}{(1-b)q}\Big)\geq(1-b)^wp_*f_M\Big(-\frac{K(X_B,Y_R)}{(1-b)q}\Big).
\]
By~\eqref{eq:lambdaM} and $b<\mu$, the value of $f_M$ here is less than $1-\delta$. As $f_M(u)\geq1+u$, we obtain $K(X_B,Y_R)>\delta(1-b)q>0$. Every term of $K(X_B,Y_R)$ vanishes if $b=0$, so $b>0$. If $q=1$, the excess on $X_B\times(Y\setminus Y_R)$ vanishes, so~\ref{it:M1} would give $K(X_B,Y_R)=0$. Thus $0<b,q<1$, and $\eta=K(X_B,Y_R)/(bq)$ is positive. Then $b\eta>\delta(1-b)>\delta(1-\mu)$ and $K(X_B,Y_R)/((1-b)q)=b\eta/(1-b)$.

Now we use failure of the blue step and let the total weights of $Y_R$ and $Y\setminus Y_R$ vary. Using the $X_B$ row of~\eqref{eq:excess-array} in~\ref{it:M3} with the parts $Y_R$ and $Y\setminus Y_R$, we obtain
\[b^w\Big(qf_M(\eta)+(1-q)f_M\Big(-\frac{q\eta}{1-q}\Big)\Big)<\mu^w.\]
By~\eqref{eq:chord} with $\psi=f_M$, we may replace $q$ by $p_*$ in this inequality, as $p_*<q$.

In summary, for every large $M$ we have $0<b<\mu$, $\eta>0$ and the three inequalities
\begin{gather}
 b\eta>\delta(1-\mu),\qquad(1-b)^wp_*f_M\Big(-\frac{b\eta}{1-b}\Big)<\lambda_M,\label{eq:redfail}\\
 b^w\Big(p_*f_M(\eta)+(1-p_*)f_M\Big(-\frac{p_*\eta}{1-p_*}\Big)\Big)<\mu^w.\label{eq:bluefail}
\end{gather}

Before passing to the limit, we show that $\eta$ is bounded. Keeping only the first term in~\eqref{eq:bluefail} and taking $w$th roots, we obtain $bp_*^{1/w}f_M(\eta)^{1/w}<\mu$. For $M\geq2w$, as $\eta\geq0$, we have
\[f_M(\eta)^{1/(2w)}=\Big(1+\frac{\eta}{M}\Big)^{M/(2w)}\geq1+\frac{\eta}{2w}\geq\frac{\eta}{2w}.\]
By the last display and $p_*\geq p/2$ for large $M$, we obtain $b\eta^2\leq4w^2\mu\,(p/2)^{-1/w}$. As $b\eta>\delta(1-\mu)$, this bounds $\eta=b\eta^2/(b\eta)$. We may therefore take a subsequence of values of $M$ on which $(b,\eta)$ converges to some $(b_\infty,\eta_\infty)$ with $0\leq b_\infty\leq\mu<1$ and $\eta_\infty\geq0$.

If $u_M\to u$, then $M\log(1+u_M/M)\to u$, and so $f_M(u_M)\to e^u$. Moreover $p_*\to p$ and $\lambda_M\to\lambda$. Along the subsequence, the limits of~\eqref{eq:bluefail} and of the second inequality in~\eqref{eq:redfail} are
\[b_\infty^w\varphi_p(\eta_\infty)\leq\mu^w\qquad\text{and}\qquad \rho(b_\infty,\eta_\infty)\leq\lambda.\]
By the first inequality and~\eqref{eq:kappa-bound}, we have $\rho(b_\infty,\eta_\infty)\geq\kappa>\lambda$, which contradicts the second. This proves the claim.
\end{proof}

\section{More colors}\label{sec:more}

For $R_r(k)$, the pages need bounds on $R(j,k,\ldots,k)$ for every $j\leq k$, and we prove them level by level as in Section~\ref{sec:outlineapps}.

In this section, we color the edges of a complete graph with the $r$ colors in $[r]$, and we call the color $1$ red. For a vertex $v$ and $i\in[r]$, we write
$N_i(v)$ for the set of vertices joined to $v$ by an edge of color $i$, and we let $N_R(v)=N_1(v)$ and
$N_B(v)=N_2(v)\cup\dots\cup N_r(v)$. The red density $d_R(X,Y)$ and the red density of a coloring are defined as before.

The argument of Erd\H{o}s and Szekeres shows that for all $L_1,\dots,L_r>0$ with
$L_1+\dots+L_r=1$,
\begin{equation}\label{eq:ESmulti}
R(a_1,\dots,a_r)\leq\prod_{i=1}^rL_i^{-(a_i-1)}.
\end{equation}

\subsection{The weighted induction for \texorpdfstring{$r$}{r} colors}\label{sec:multi}

\begin{figure}[ht]
\centering
\begin{tikzpicture}[x=1cm,y=1cm,scale=0.7,
  vtx/.style={circle,fill=black,inner sep=1.4pt},
  rede/.style={red!75!black,thick},
  bluee/.style={blue!70!black,thick,dashed},
  greene/.style={green!50!black,thick,dotted}]
\draw[rounded corners=10pt] (0,0) rectangle (5,5.2);
\node at (2.5,5.6) {$X$};
\draw[blue!70!black,rounded corners=6pt,fill=blue!6] (0.3,3.6) rectangle (3.3,4.9);
\node[blue!70!black,font=\footnotesize] at (1.8,4.25) {$X_2$};
\draw[green!50!black,rounded corners=6pt,fill=green!6] (0.3,1.95) rectangle (3.3,3.25);
\node[green!50!black,font=\footnotesize] at (1.8,2.6) {$X_3$};
\draw[red!75!black,rounded corners=6pt,fill=red!6] (0.3,0.3) rectangle (3.3,1.6);
\node[red!75!black,font=\footnotesize] at (1.8,0.95) {$X_R$};
\node[vtx,label={[label distance=1pt]below:$v$}] (i) at (4.3,2.6) {};
\foreach \y in {3.9,4.25,4.6} \draw[bluee,shorten <=2pt] (i) -- (3.3,\y);
\foreach \y in {2.25,2.6,2.95} \draw[greene,shorten <=2pt] (i) -- (3.3,\y);
\foreach \y in {0.6,0.95,1.3} \draw[rede] (i) -- (3.3,\y);
\draw[rounded corners=10pt] (6.6,0) rectangle (9.8,5.2);
\node at (8.2,5.6) {$Y$};
\draw[rounded corners=6pt,fill=gray!8] (6.9,0.3) rectangle (9.5,2.2);
\node[font=\footnotesize] at (8.2,1.25) {$Y\setminus Y_R$};
\draw[red!75!black,rounded corners=6pt,fill=red!22] (6.9,2.6) rectangle (9.5,4.9);
\node[red!75!black,font=\footnotesize] at (8.35,3.75) {$Y_R$};
\foreach \y in {3.2,3.75,4.3} \draw[rede] (i) -- (6.9,\y);
\end{tikzpicture}
\caption{The sets at a pivot $v$ for three colors, where $X_i=N_i(v)\cap X$ and $X_B=X_2\cup X_3$. The red step keeps $X_R$ and $Y_R$. If the blue step succeeds, the pair $(X_i,Y)$ keeps at least the fraction $h_i^w$ of the potential for some $i$.}
\label{fig:multi}
\end{figure}
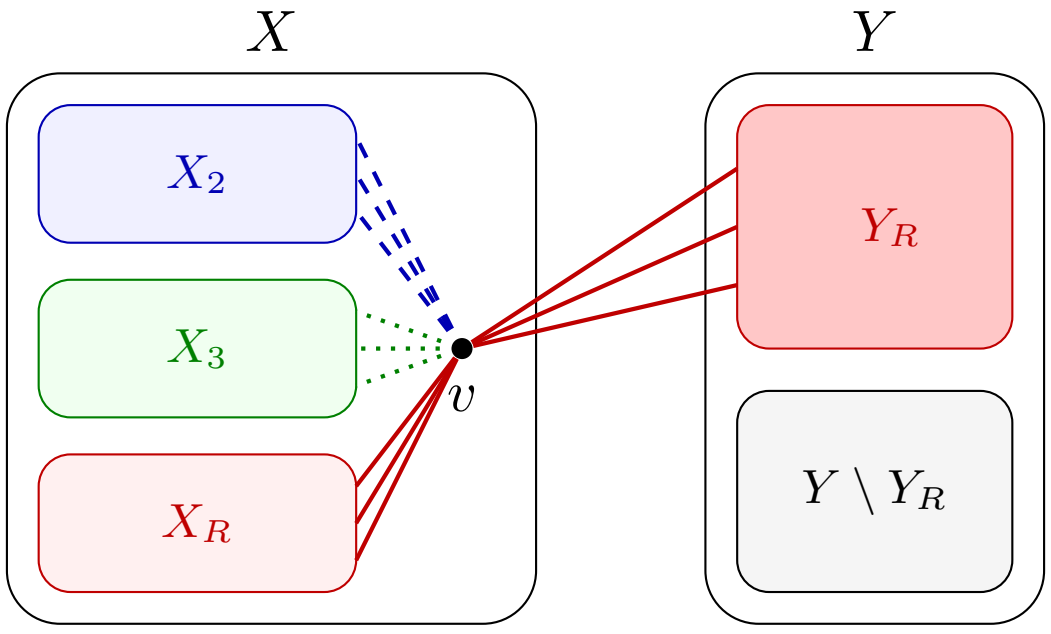

At a pivot $v$, we first treat all nonred colors as one blue color, with numbers $h_i$ summing to at most $\mu$. If the blue step succeeds, the subadditivity~\eqref{eq:partition} yields a nonred color $i$ whose part keeps at least the fraction $h_i^w$ of the potential (Figure~\ref{fig:multi}).

For $r=2$ and $h_2=\mu$, the following theorem follows from Lemma~\ref{lem:cut} and Theorem~\ref{thm:weighted} as in the proof of Corollary~\ref{cor:pair-bound}.

\begin{theorem}[The weighted induction for $r$ colors]\label{thm:multi}
Let $p,\mu\in(0,1)$, $w>0$ and $0<\lambda<\kappa(p,\mu,w)$. There are $0<p'<p$ and $D\geq1$ with the following property.

Let $r\geq2$ and let $k,\ell_2,\ldots,\ell_r$ be positive integers. Let $h_2,\ldots,h_r>0$ with $\sum_{i=2}^rh_i\leq\mu$. Let $C\geq1$, and suppose that
\[
 R(j,\ell_2,\ldots,\ell_r)\leq C\lambda^{-j}\qquad\text{for }1\leq j\leq k.
\]
Then every $r$-coloring of $K_N$ with red density at least $p'$ and
\[
 N\geq D\Big(C\lambda^{-k}\prod_{i=2}^rh_i^{-w\ell_i}\Big)^{1/(1+w)}
\]
contains a red $K_k$ or a $K_{\ell_i}$ of color $i$ for some $i\geq2$.
\end{theorem}
\begin{proof}
The potential depends only on the red edges, so Claim~\ref{cl:dich} and~\eqref{eq:partition} apply when all nonred colors are grouped together as blue. We follow the proofs of Corollary~\ref{cor:pair-bound} and Theorem~\ref{thm:weighted}, with $M$ and $p_*$ as in Claim~\ref{cl:dich}, $p'=p-1/(2M)$ and $D=3(2M)^{M/(1+w)}$. As in the proof of Corollary~\ref{cor:pair-bound}, Lemma~\ref{lem:cut} gives a partition $(X,Y)$ of the vertices with $|X|,|Y|\geq N/3$ and $d_R(X,Y)\geq p'$, and by~\eqref{eq:uniform} its potential satisfies
\[
 \Phi_0=\Phi(X,Y)\geq(p'-p_*)^M(N/3)^{1+w}\geq(p'-p_*)^M(2M)^MC\lambda^{-k}\prod_{i=2}^rh_i^{-w\ell_i}=C\lambda^{-k}\prod_{i=2}^rh_i^{-w\ell_i}.
\]

While $\Phi(X,Y)\geq|Y|$, we take the vertex $v$ given by Claim~\ref{cl:dich}. If $\Phi(X_R,Y_R)\geq\lambda\Phi(X,Y)$, we take the red step as in the proof of Theorem~\ref{thm:weighted}. Otherwise $\Phi(X_B,Y)\geq\mu^w\Phi(X,Y)$. The sets $X_i=X\cap N_i(v)$ with $2\leq i\leq r$ partition $X_B$. By~\eqref{eq:partition} and $\sum_ih_i\leq\mu$, we have
\[
 \sum_{i=2}^r\Phi(X_i,Y)^{1/w}\geq\Phi(X_B,Y)^{1/w}\geq\mu\,\Phi(X,Y)^{1/w}\geq\sum_{i=2}^rh_i\,\Phi(X,Y)^{1/w}.
\]
Thus some $i$ satisfies $\Phi(X_i,Y)\geq h_i^w\Phi(X,Y)$. We replace $(X,Y)$ by $(X_i,Y)$ and call $v$ a pivot in color $i$.

Each step keeps the potential positive and removes $v$ from the first set, so we stop at a pair $(X',Y')$ with $\Phi(X',Y')<|Y'|$. As in the proof of Theorem~\ref{thm:weighted}, the pivots of each color form a clique of that color, and $Y'$ lies in the red neighborhood of every red pivot. Let $k_0$ be the number of red pivots and $n_i$ the number of pivots in color $i$. If $k_0\geq k$ or $n_i\geq\ell_i$ for some $i$, we are done. Otherwise $1\leq k-k_0\leq k$ and $n_i<\ell_i$ for every $i$. As $h_i<1$, we obtain
\[
 |Y'|>\Phi(X',Y')\geq\lambda^{k_0}\prod_{i=2}^rh_i^{wn_i}\,\Phi_0\geq C\lambda^{-(k-k_0)}\geq R(k-k_0,\ell_2,\ldots,\ell_r).
\]
Hence $Y'$ contains a red $K_{k-k_0}$, which the red pivots extend to a red $K_k$, or a $K_{\ell_i}$ of some color $i\geq2$.
\end{proof}

\subsection{From one level to the next}\label{sec:levels}

Fix $r\geq2$. At level $s$, we bound $R(a_1,\ldots,a_{r-s},k,\ldots,k)$ as in the following definition. We write $I$ for the set of the last $s$ colors, and we call the other $r-s$ colors \emph{free}.

\begin{definition}\label{def:level}
For $0\leq s\leq r$, $0\leq S\leq1$ and $B\geq1$, we say that $(S,B)$ is \emph{$s$-admissible} if there is a constant $C\geq1$ such that
\begin{equation}\label{eq:level-bound}
 R(a_1,\ldots,a_{r-s},\underbrace{k,\ldots,k}_{s})
 \leq CB^k\prod_{i=1}^{r-s} L_i^{-a_i}
\end{equation}
for all positive integers $a_1,\ldots,a_{r-s}$ and $k$ and all coefficients $L_1,\ldots,L_{r-s}>0$ of sum at most $S$.
\end{definition}
As in~\eqref{eq:ESmulti}, each free color $i$ has its own factor $L_i^{-a_i}$, and the colors in $I$ together give the factor $B^k$. At level $0$, the coefficients can be enlarged to have sum one, so $(1,1)$ is $0$-admissible by~\eqref{eq:ESmulti}. At level $r$, \eqref{eq:level-bound} implies $R_r(k)\leq CB^k$.

Since $R$ is symmetric in its arguments, any color in $I$ may play the role of red.

In Theorem~\ref{thm:levels} below, the sum of the new coefficients is at most $T$, the smaller of two numbers. The first number $1-sp$ ensures that some color in $I$ is dense if no vertex has many neighbors in a free color. The second number $U$ below bounds the sum of the new coefficients of the free colors when red has the coefficient $\lambda$ at level $s-1$ and each other color in $I$ has $h_i=h$. If $c_i$ is the coefficient of the free color $i$ at level $s-1$ and $h_i$ is its number in Theorem~\ref{thm:multi}, its new coefficient is $(c_ih_i^w)^{1/(1+w)}$ by Theorem~\ref{thm:multi}. If the $c_i$ sum to at most $S-\lambda$ and the $h_i$ to at most $\mu-(s-1)h$, then H\"older's inequality yields
\[
 \sum_i(c_ih_i^w)^{1/(1+w)}\leq\Big(\sum_i c_i\Big)^{1/(1+w)}\Big(\sum_i h_i\Big)^{w/(1+w)}\leq\big[(S-\lambda)(\mu-(s-1)h)^w\big]^{1/(1+w)}=U,
\]
with equality when both lists are proportional and attain these sums.

\begin{theorem}\label{thm:levels}
Let $1\leq s\leq r$, and suppose that $(S,B)$ is $(s-1)$-admissible. Let $0<p\leq1/s$ with $p<1$, let $\mu\in(0,1)$, $w,h>0$ and $0<\lambda<\kappa(p,\mu,w)$, and suppose that $\lambda\leq S$ and $(s-1)h\leq\mu$. Then $(T,B')$ is $s$-admissible, where
\[
 U=\big[(S-\lambda)(\mu-(s-1)h)^w\big]^{1/(1+w)},\qquad
 T=\min\{1-sp,\,U\}
 \qquad\text{and}\qquad
 B'=\Big(\frac{B}{\lambda h^{w(s-1)}}\Big)^{1/(1+w)}.
\]
\end{theorem}
\begin{proof}
Let $m=r-s$. Let $p'<p$ and $D$ be as in Theorem~\ref{thm:multi} for $p,\mu,w,\lambda$, and let $C_0$ be the constant for $(S,B)$ at level $s-1$. Let $C_1$ be sufficiently large in terms of $p-p'$, $D$ and $C_0$. As the definition requires, the hypotheses yield $0\leq T\leq1$ and $B'>1$.

Fix $k$ and $L_1,\ldots,L_m>0$ of sum at most $T$. We show that every coloring of $K_N$ with $N\geq C_1{B'}^k\prod_iL_i^{-a_i}$ contains a $K_k$ in a color in $I$ or a $K_{a_i}$ in the free color $i$ for some $i$. Suppose not. With $k$ and the coefficients fixed, we take a counterexample with $a_1+\dots+a_m$ minimal.

A $K_1$ is a single vertex, so every $a_i\geq2$. If, for some $i$, a vertex has at least $L_iN$ neighbors in the free color $i$, then its neighborhood in this color has at least
\[C_1{B'}^kL_i^{-(a_i-1)}\prod_{j\neq i}L_j^{-a_j}\]
vertices. By the minimality, this neighborhood contains a $K_k$ in a color in $I$, a $K_{a_j}$ in the free color $j$ for some $j\neq i$, or a $K_{a_i-1}$ in color $i$. The last extends through the vertex to a $K_{a_i}$ in color $i$, so in each case we obtain a contradiction. Thus each vertex has fewer than $TN$ neighbors in the free colors together if $m>0$, and none if $m=0$. Hence these colors have density at most $TN/(N-1)$. As $T\leq1-sp$ and $N\geq C_1$ is large, the densest color in $I$ has density at least
\[
 \frac1s\Big(1-\frac{TN}{N-1}\Big)=\frac{1-T}s-\frac{T}{s(N-1)}\geq p-\frac{T}{s(N-1)}\geq p'.
\]
We call it red.

We give red the coefficient $\lambda$ at level $s-1$ and set $h_i=h$ for each of the other $s-1$ colors in $I$. If $m=0$, these are all the coefficients and numbers $h_i$, and their sums are at most $S$ and $\mu$ by the hypotheses $\lambda\leq S$ and $(s-1)h\leq\mu$. If $m>0$, then $U\geq T\geq L_1>0$, so both $S-\lambda$ and $\mu-(s-1)h$ are positive. We give the free color $i$ the coefficient $c_i=(S-\lambda)L_i/U$ at level $s-1$ and set $h_i=(\mu-(s-1)h)L_i/U$. As $\sum_iL_i\leq T\leq U$, the coefficients at level $s-1$ sum to at most $S$ and the $h_i$ to at most $\mu$. Moreover, $c_ih_i^w=L_i^{1+w}$ by the definition of $U$.

For $1\leq j\leq k$, the bound at level $s-1$ yields
\[
 R(j,a_1,\ldots,a_m,\underbrace{k,\ldots,k}_{s-1})
 \leq C_0B^k\lambda^{-j}\prod_{i=1}^mc_i^{-a_i}.
\]
We apply Theorem~\ref{thm:multi} with red as color $1$, with $\ell_i$ equal to $a_i$ or $k$ and with the $h_i$ just chosen for the other colors, and with $C_0B^k\prod_ic_i^{-a_i}\geq1$ in place of $C$. Its bound on $N$ is
\[
 DC_0^{1/(1+w)}\Big(\frac{B}{\lambda h^{w(s-1)}}\Big)^{k/(1+w)}\prod_{i=1}^m\big(c_ih_i^w\big)^{-a_i/(1+w)}
 =DC_0^{1/(1+w)}{B'}^k\prod_{i=1}^mL_i^{-a_i}\leq N.
\]
Thus Theorem~\ref{thm:multi} gives a $K_k$ in a color in $I$ or a $K_{a_i}$ in a free color $i$, a contradiction. We increase $C_1$ by one for integer rounding and obtain~\eqref{eq:level-bound}.
\end{proof}

\subsection{Proof of \texorpdfstring{Theorem~\ref{thm:three}}{Theorem 1.2}}\label{sec:threecolors}

We now apply Theorem~\ref{thm:levels} level by level with explicit parameters.

\begin{table}[ht]
\centering\small
\setlength{\tabcolsep}{4pt}
\begin{tabular}{cc|rrrrr|r|rr}
$r$&$s$&$p$&$w$&$\lambda$&$\mu$&$h$&$z$&$T$&$B'<$\\ \hline
3&1&0.59&2.39&0.21&0.31&--&5.29&0.408&1.585\\
3&2&0.41&0.57&$1/5$&0.51&0.37&2.48&0.18&5.363\\
3&3&$1/3$&0.29&0.18&0.58&0.29&1.98&0&24.24\\ \hline
4&1&0.472&2.022&0.122&0.411&--&4.46&0.528&2.006\\
4&2&0.334&0.382&0.165&0.568&0.305&2.17&0.332&8.464\\
4&3&0.279&0.168&0.164&0.617&0.24&1.74&0.163&44.13\\
4&4&$1/4$&0.099&0.163&0.63&0.21&1.57&0&249.23
\end{tabular}
\caption{The applications of Theorem~\ref{thm:levels}. For each $r$, the first row receives the $0$-admissible pair $(S,B)=(1,1)$, and each row passes the listed $T$ and bound on $B'$ to the next row as $S$ and $B$. The column $z$ gives the value of $z$ in Lemma~\ref{lem:witness}.}\label{tab:levels}
\end{table}

\begin{table}[ht]
\centering\small
\setlength{\tabcolsep}{4pt}
\begin{tabular}{cc|rrrrr|rr}
$r$&$s$&$\xi$&$b_z<$&$(\xi-1)(1-p)\log z<$&$w(1-b_z)>$&$\kappa(p,\mu,w)>$&$1-sp$&$U\geq$\\ \hline
3&1&3.5311&0.27587&1.72871&1.73067&0.21022&0.41&0.40851\\
3&2&1.6068&0.42655&0.32517&0.32686&0.20003&0.18&0.18015\\
3&3&1.32666\ldots&0.47986&0.14877&0.15084&0.18011&0&0\\ \hline
4&1&2.63312&0.36097&1.28925&1.29211&0.12207&0.528&0.52835\\
4&2&1.39078&0.47153&0.20164&0.20187&0.16510&0.332&0.33206\\
4&3&1.20646&0.50650&0.08246&0.08290&0.16409&0.163&0.16314\\
4&4&1.1425&0.51243&0.04821&0.04826&0.16309&0&0
\end{tabular}
\caption{Values for checking Table~\ref{tab:levels}, row by row. The columns from $\xi$ to $\kappa(p,\mu,w)$ give the values in Lemma~\ref{lem:witness} with the listed $p,\mu,w,z$, and $w(1-b_z)$ and the bound on $\kappa(p,\mu,w)$ are computed with the rounded $b_z$. The last two columns give the two numbers whose minimum is rounded down to $T$.}\label{tab:check}
\end{table}

\begin{proof}[Proof of Theorem~\ref{thm:three}]
We apply Theorem~\ref{thm:levels} along the rows of Table~\ref{tab:levels}. A pair $(S,B)$ stays $(s-1)$-admissible when $B$ is increased, so we may use the rounded bound on $B'$ as $B$. In each row, Table~\ref{tab:check} shows that the hypothesis of Lemma~\ref{lem:witness} holds with the listed $z$ and that the lemma implies $\lambda<\kappa(p,\mu,w)$. We have $p\leq1/s$, $(s-1)h\leq\mu$ and $\lambda\leq S$. At $s=1$, the theorem does not use $h$. The column $T$ gives $\min\{1-sp,U\}$ rounded down, which is allowed since $(T,B')$ stays $s$-admissible when $T$ decreases. For instance, the second row for $r=3$ receives $(S,B)=(0.408,1.585)$ from the first row. Here $S-\lambda=0.408-1/5=0.208$ and $\mu-h=0.51-0.37=0.14$, and we obtain
\[
 U=(0.208\cdot0.14^{0.57})^{1/1.57}>0.18=1-sp
 \qquad\text{and}\qquad
 B'=\big(5\cdot1.585\cdot0.37^{-0.57}\big)^{1/1.57}<5.363.
\]
Thus $T=0.18$. The other rows are checked in the same way. The last row has $s=r$, so~\eqref{eq:level-bound} implies $R_r(k)\leq C{B'}^k$. The last rows give $B'<24.24$ for $r=3$ and $B'<249.23$ for $r=4$, so the constant $C$ is absorbed for all sufficiently large $k$.
\end{proof}

\section{The inductions of Lu and Wang and of Chen, Fan and Wang}\label{sec:related}

What follows in this section is our understanding of these two papers~\cite{LW,CFW}, based on our questions to Claude (Anthropic) and ChatGPT (OpenAI) about them.

\parhead{Lu and Wang.} The fraction that a red step is guaranteed to keep in the induction of Lu and Wang~\cite{LW} is smaller than ours. Their potential is ours at uniform weights, except that the subtracted density depends on the sizes of the cliques still needed. When no big blue step applies, they choose a pivot with $|X_B|$ at most about $\mu|X|$, whose blue step passes to $(X_B,Y_R)$. In the notation of Section~\ref{sec:wi}, with the weight of $Y_R$ equal to $p$, their limiting bound for the blue step is $b^wpe^\eta$ in place of our $b^w\varphi_p(\eta)$, and they also require $b\leq\mu$. Thus failure of their blue step requires $(\eta,b)$ to lie on or below the curve $b=\mu\min\{1,(pe^\eta)^{-1/w}\}$, which lies on or above the curve $b=b(\eta)$. The minimum of $\rho$ over the region $0\leq b\leq\mu\min\{1,(pe^\eta)^{-1/w}\}$, $\eta\geq0$, is
\begin{equation}\label{eq:LWfraction}
 (1-\mu)^wp^{1/(1-\mu)}.
\end{equation}
This is the guaranteed fraction in the induction of Lu and Wang, as any $\lambda$ below it can be used in their induction under the hypotheses of~\cite[Lemma~2.1]{LW}. One can check that this minimum is attained only at $b=\mu$ and $\eta=\log(1/p)$, a point above the curve $b=b(\eta)$ (Figure~\ref{fig:curves}). As the minimum defining $\kappa(p,\mu,w)$ is attained (proof of Lemma~\ref{lem:witness}), $\kappa(p,\mu,w)$ is strictly larger than~\eqref{eq:LWfraction}. With~\eqref{eq:LWfraction} in place of $\kappa(p,\mu,w)$ and with $p=1/2$, $w=3$ and $\mu=3/7$, the pair $(\lambda,1-\lambda)$ from the Erd\H{o}s--Szekeres bound with $\lambda$ just below~\eqref{eq:LWfraction} gives a base of about $3.946$ in~\eqref{eq:diag}. With $\kappa(p,\mu,w)$, Corollary~\ref{cor:es} gives $3.628$ with $w=1$ and $\mu=19/40$. For $w=1$, \eqref{eq:LWfraction} gives the condition of Gupta, Ndiaye, Norin and Wei~\cite[Lemma~12]{GNNW}.

Lu and Wang obtain $R(k,k)\leq3.69507^k$ by combining their induction with a descent, while our proof of Theorem~\ref{thm:main} uses no descent. A descent is a sequence of blue steps taken before the induction. They keep the set $Y$ of pages fixed, and every vertex that they keep in $X$ has many red neighbors in $Y$. If the current set $X$ has high red density, they apply a bound proved earlier for such colorings inside $X$. Otherwise some vertex of $X$ has a large blue neighborhood in $X$. They add this vertex to the blue clique and pass to its blue neighborhood. This lowers by one the size of the blue clique still needed in $X$, and each remaining vertex keeps its red neighbors in $Y$. When this size reaches a fixed fraction of $k$, they apply their induction to the current set $X$ and the set $Y$. Later descents use bounds proved in earlier ones. With the initial off-diagonal bound fixed, no finite combination of their proof rules gives a base below $e^{1.305}$.

\parhead{Chen, Fan and Wang.} Chen, Fan and Wang~\cite{CFW} differ from us in the choice of the pivot. Like us, they maximize a potential over weights on both sets. Under their conditions, they show that every vertex of $X$ with positive weight can serve as the pivot, while we show that one such vertex exists (Claim~\ref{cl:max}\ref{it:M2}). Our induction needs only one such vertex at each step. Their proof of this stronger claim uses an additional exponent $0<\beta<1$. They add $\beta$ and a factor $|Y|^{1-1/\beta}$ to the potential and maximize it also over pairs of subsets. For $\beta=1$ their potential is ours. For $\beta<1$ the factor grows when pages are removed. So at a maximal pair every set $V$ of pages has weight at most $(|V|/|Y|)^{1-\beta}$, in particular each page has weight at least $(1-\beta)/|Y|$, and from this they deduce that every vertex of $X$ with positive weight has red neighbors of total weight at least $p$ in $Y$. They take $\beta=0.999999$.

With $\beta=1$, our proof avoids this exponent and the loss that it brings. For a given $\beta<1$, their condition says that $\lambda$ lies below $\kappa(p,\mu,\beta w)^{1/\beta}$. As $\log\varphi_p$ is convex and vanishes at $0$, the substitution $\eta=wu$ in Definition~\ref{def:kappa} shows that $\kappa(p,\mu,w)^{1/w}$ increases strictly with $w$, so $\kappa(p,\mu,\beta w)^{1/\beta}<\kappa(p,\mu,w)$ for every $0<\beta<1$. The loss tends to zero as $\beta\to1$, since $\kappa(p,\mu,\beta w)^{1/\beta}\to\kappa(p,\mu,w)$. Indeed, in the proof of Lemma~\ref{lem:witness} the minimum is attained at the unique zero of $H$, which increases in $\eta$ and depends continuously on $w$, so $\kappa(p,\mu,w)$ is continuous in $w$. So for fixed $p$, $\mu$ and $w$, every $\lambda<\kappa(p,\mu,w)$ satisfies their condition for some $\beta<1$, and the exponent does not change the bases that can be reached.

Their proof of $R(k,k)\leq3.4451^k$ uses a computer, while we check the inequalities $\lambda<\kappa(p,\mu,w)$ by hand with Lemma~\ref{lem:witness}. They check their condition numerically for $803$ parameter choices, and they combine their step with off-diagonal bounds improved in stages and a final diagonal descent, certified by about ten thousand computed bounds.

\section{Concluding remarks}\label{sec:concluding}

How far can we go if we read the books again and again? For two colors and for several colors, we already used the weighted induction to improve the off-diagonal bounds that it needs. Using it again inside descents can give better bases, as we sketch below.

In a descent of Lu and Wang (Section~\ref{sec:related}), Corollary~\ref{cor:pair-bound} can replace their bound for a sufficiently large subset of $X$ with high red density. For a fixed $p_0>0$, every remaining vertex of $X$ has at least $p_0|Y|$ red neighbors in $Y$ throughout the descent. When the descent stops, if $Y$ contains no blue $K_k$, Theorem~\ref{thm:weighted} with an admissible pair $(\lambda,\nu)$, where $\lambda<\kappa(p_0,\mu,w)$, applies once the sets satisfy~\ref{it:W2}.

This approach would yield $3.499$ without a computer. The proof of Lemma~\ref{lem:pair} with $p=0.7305$, $w=3$ and $z=7.25$ shows that the pair $(0.2695,0.77)$ is admissible. With Lemma~\ref{lem:degree} and one application of Corollary~\ref{cor:pair-bound} in each color, this pair yields the admissible pair $(0.528,0.528)$. Using this pair both for dense subsets and at the end of the descent, a descent would give the admissible pair $(0.781,0.2695)$, and by symmetry $(0.2695,0.781)$ is also admissible. With $p=1/2$, $w=3/5$ and $\mu=0.476$, the latter gives the diagonal base $(0.2695\cdot0.781\cdot0.476^{3/5})^{-5/8}<3.499$. We do not carry this out, as we prefer simpler proofs.

We can go further with computer calculations. Descents can also lower a bound on $R(k,\ell)$ for $\ell/k$ in an interval, and the next descent uses the improved bound. From one off-diagonal bound, a diagonal descent over $164$ intervals of $\ell/k$ gave a base of about $3.456$. Starting from a different off-diagonal bound, several rounds of off-diagonal descents followed by a new diagonal descent gave about $3.44352$. As we do not claim these bases as results, we do not provide ancillary files for them.

We wonder whether there is a lower bound like that of Lu and Wang for descents with the weighted induction in which the off-diagonal bound used on the pages may come from an earlier descent.

For a single application of the weighted induction with the multicolor Erd\H{o}s--Szekeres bound, the best base we found numerically was about $26.159$ for $r=3$, and for $r=4$ we found no improvement on $256$. Theorem~\ref{thm:levels} holds for every $r\geq2$, but we found parameters giving a base below $r^r$ only for $r\leq4$. For $r=5$, level $5$ needs $R(a,k,k,k,k)\leq C\lambda^{-a}B^k$ for all $1\leq a\leq k$, while our bound on $R_4(k)=R(2,k,k,k,k)$ implies this only for $a=2$. A numerical search for $r=5$ found no base below $5^5=3125$. We do not know whether better parameters exist. For large $r$, we do not know how the best base obtained by iterating Theorem~\ref{thm:levels} compares with $r^r$.

A better blue step might give a larger guaranteed fraction. At a pivot, our blue step passes to the blue neighbors in $X$ and then moves weight between two parts of $Y$. Let $P$ and $Q$ be weights on $X$ and $Y$ maximizing the potential, and suppose that $P(X_B)>0$. For fixed $Q$, the numbers $c_x(Q)$ on $X_B$ do not change when we restrict $X$ to $X_B$. By~\eqref{eq:holder} and its equality case, conditioning $P$ on $X_B$ then gives the best weights on $X_B$. In our estimate, we keep $P_{X_B}$ while we change the page weights. Can we prove a larger lower bound for the red step by choosing the weights on $X_B$ again for the new page weights? Choosing a second pivot before moving the weights in $Y$ might also help. We do not know how much more weight the books can carry.

\parhead{Use of AI tools.}
The authors made extensive use of ChatGPT (OpenAI) and Claude (Anthropic) in developing the arguments, writing computer code for the calculations in Section~\ref{sec:concluding} and preparing the text and figures of this paper. The authors have verified all results and take full responsibility for the content of the paper.

\begingroup\small
\phantomsection
\endgroup

\end{document}